\documentclass[12pt, a4paper]{article}

\usepackage{lscape}
\usepackage{amsfonts}
\usepackage{amssymb,amsthm,amsmath,color,mathrsfs}
\usepackage[T1]{fontenc}
\usepackage{lmodern}
\usepackage{hyperref}
\usepackage{tikz-cd}

\newtheorem{Th}{Theorem}[section]
\newtheorem{Cor}[Th]{Corollary}

\newtheorem{Prop}[Th]{Proposition}
\newtheorem{Res}[Th]{Result}

\theoremstyle{definition}
\newtheorem{Def}[Th]{Definition}
\newtheorem{Not}[Th]{Note}
\newtheorem{Rem}[Th]{Remark}
\newtheorem{Ex}[Th]{Example}

\newcommand{\R}{\mathbb R}

\newcommand{\N}{\mathbb N}

\newcommand{\K}{\mathbb K}

\begin{document}

\title{Line Integral in an Exponential Vector Space}
\author{Priti Sharma\footnote{Bangabasi College, 19, Rajkumar Chakraborty Sarani, Kolkata - 700009, INDIA, e-mail : mspriti23@gmail.com} and Sandip Jana\footnote{Department of Pure Mathematics; University of Calcutta; 35, Ballygunge Circular Road; Kolkata-700019, INDIA, e-mail : sjpm@caluniv.ac.in}}
\date{}
\maketitle

\maketitle

\begin{abstract}
In this paper we develop the theory of line integral to evaluate a real valued function along a continuous curve in a special type of topological exponential vector space (evs), namely, the `bounded primitive' evs. Exponential vector space is an ordered algebraic structure which is an extension of a vector space, in some sense. For defining the line integral, the concept of comparing function in a bounded primitive evs is introduced. We discuss some basic properties of the line integral and deduce several necessary and sufficient conditions for the existence of the same. It is shown that the collection of all non-negative integrable functions on some suitable curve in a bounded primitive evs again forms a topological evs. Lastly, we construct an order-functional on the evs of non-negative integrable functions applying the line integral.
\end{abstract}



\section{Introduction}

\textit{Contour integration} is an important tool in the theory of complex analysis. In the present article we have introduced the concept of \textit{line integral} on some topological exponential vector space.

A topological exponential vector space (evs) being path connected, contains a large collection of continuous curves. It is interesting to investigate `how does a real valued function on these evs behave or rather accumulate along the curves'. Since in general, the tools like `distance between two points', `length of a curve' are not available in an arbitrary topological evs, so it becomes challenging to introduce the concept of line integral in a conventional way to such spaces. To overcome these hurdles we have introduced the concept of \emph{comparing function} in a special category of topological evs namely, \emph{bounded primitive} evs. Using this non-negative comparing function we have categorized the continuous curves in a bounded primitive evs which have some sort of \emph{finite variation}. Finally we have developed the concept of line integral of a bounded real valued function along such curves in a bounded primitive evs.

To start our study, let us take a glance at the basics of exponential vector space (evs) which was initially introduced by S. Ganguly et al. in the paper \cite{C(X)} with the name `\emph{quasi vector space}'. Later the term `\emph{exponential vector space}' was adopted by Priti Sharma and Sandip Jana in \cite{evs}. The definition of an exponential vector space is as follows :

\begin{Def}\cite{evs} Let $(X,\leq)$ be a partially ordered set, `$+$' be a binary operation on 
$X$ [called \emph{addition}] and `$\cdot$'$:K\times X\to  X$ be another composition [called \emph{scalar multiplication}, $K$ being a field]. If the operations and partial order satisfy the following axioms then $(X,+,\cdot,\leq)$ is called an \emph{exponential vector space} (in short \emph{evs}) over $K$.
\begin{align*}
A_1&: (X,+)\text{ is a commutative semigroup with identity } \theta\\  
A_2&: x\leq y\ (x,y\in X)\Rightarrow x+z\leq y+z\text{ and } \alpha\cdot x\leq
\alpha\cdot y,\  \forall z\in X,  \forall \alpha\in K\\ 
A_3&:\text{(i)}\ \alpha\cdot(x+y)=\alpha\cdot x+\alpha\cdot y\\ 
&\quad\text{(ii)}\ \ \alpha\cdot(\beta\cdot x)=(\alpha\beta)\cdot x\\ 
&\quad\text{(iii)}\  \ (\alpha+\beta)\cdot x \leq \alpha\cdot x+\beta \cdot x\\
&\quad\text{(iv)}\ \ 1\cdot x=x,\text{ where `1' is the multiplicative identity in }K,\\ 
& \forall\,x,y\in X,\  \forall\,\alpha,\beta\in K \\
A_4&: \alpha\cdot x=\theta \text{ iff }\alpha=0\text{ or }x=\theta\\ 
A_5&: x+(-1)\cdot x=\theta\text{ iff } x\in X_0:=\big\{z\in X:\ y\not\leq z,\,\forall\,y \in X\smallsetminus\{z\}\big \}\\ 
A_6&: \text{For each }x \in X,\, \exists\,p\in X_0\text{ such that }p\leq x.
\end{align*}   
\label{d:evs}\end{Def}

In the above definition, $X_0$ is precisely the set of all minimal elements of the evs $X$ with respect to the partial order of $X$ and forms the maximum vector space (within $X$) over the same field as that of $X$ (\cite{C(X)}). We call this vector space $X_0$ as the `\emph{primitive space}' or `\emph{zero space}' of $X$ and the elements of $X_0$ as `\emph{primitive elements}'. Conversely, given any vector space $V$, an evs $X$ can be constructed (as shown below in Example \ref{e:0}) such that $V$ is isomorphic to $X_0$. In this sense, ``exponential vector space'' can be considered as an algebraic ordered extension of vector space.

\begin{Ex} \cite{evs}
Let $X:=\big\{(r,a)\in\R\times V:r\geq0,a\in V\big\}$, where $V$ is a vector space over some field $K$. Define operations and partial order on $X$ as follows : for $(r,a),(s,b)\in X$ and $\alpha\in K$,\\
(i) $(r,a)+(s,b):=(r+s,a+b)$;\\ 
(ii) $\alpha(r,a):=(r,\alpha a)$, if $\alpha\neq0$ and $0(r,a):=(0,\theta)$, $\theta$ being the identity in $V$;\\ 
(iii) $(r,a)\leq(s,b)$ iff $r\leq s$ and $a=b$.\\ Then $X$ becomes an exponential vector space over $K$ with the primitive space $\{0\}\times V$ which is evidently isomorphic to $V$.\qed
\label{e:0}\end{Ex}

\noindent\textbf{\underline{Notation}:} For any subset $A$ in an evs $X$ we shall use the following notations throughout this paper:\\
\centerline{$\uparrow A:=\{x\in X:x\geq a \text{ for some }a\in A\}$ and
	$\downarrow A:=\{x\in X:x\leq a \text{ for some }a\in A\}$}
Also $\K$ will denote the field of all real or complex numbers.

For defining a topological exponential vector space, we need the following concepts:

\begin{Def}\cite{Nach} Let `$\leq$' be a preorder in a topological
space $Z$; the preorder is said to be \emph{closed} if its graph
$G_{\leq}(Z):=\big\{(x,y)\in Z\times Z:x\leq y\big\}$ is closed in $Z\times Z$ (endowed
with the product topology).
\end{Def}

\begin{Th} {\em\cite{Nach}} A partial order `$\leq$' in a topological
space $Z$ will be a closed order iff for any $x,y\in Z$ with
$x\not\leq y$, $\exists$ open neighbourhoods $U,V$ of $x,y$ respectively in
$Z$ such that $(\uparrow U)\cap(\downarrow V)=\emptyset$.
\label{ch1:t:closedorder}\end{Th}

\begin{Def}\cite{evs} An exponential vector space $X$ over the field $\K$ of all real or complex numbers is said to be a \emph{topological exponential vector space} if $X$ has a
topological structure with respect to which the addition, scalar
multiplication are continuous and the partial order `$\leq$' is
closed (Here $\K$ is equipped with the usual topology).
\end{Def}

\begin{Res}{\em\cite{jayeeta}} In any topological evs $X$, for a scalar $\alpha\in(0,\infty)$ and a non zero element $x$ we have $\alpha x\neq x$, provided $\alpha\neq 1$. Thus every non-zero topological evs is uncountable.
\label{resunc}\end{Res}

\begin{Rem} It now follows that if $ X $ is a topological exponential vector space over the field $ \K $, then the primitive space $ X_0 $ becomes a topological vector space, since restriction of a continuous function is continuous. Moreover from the characterization of closed order (Theorem \ref{ch1:t:closedorder}) it follows that every topological evs is Hausdorff and hence the primitive space $ X_0 $ becomes a Hausdorff topological vector space over $ \K $. We first cite an example which will be useful in the sequel.
\label{ch1:rem:htvs}\end{Rem}

\begin{Ex}\cite{mor} Let $X:=[0,\infty)\times V$, where $V$ is a vector space over the field $\K$. Define operations and partial order on $X$ as follows : for $(r,a),(s,b)\in X$ and $\alpha\in\K$,\\
	(i) $(r,a)+(s,b):=(r+s,a+b)$\\ 
	(ii) $\alpha(r,a):=(|\alpha|r,\alpha a)$\\ 
	(iii) $(r,a)\leq(s,b)$ iff $r\leq s$ and $a=b$.\\
	Then $[0,\infty)\times V$ becomes an exponential vector space with the primitive space $\{0\}\times V$ which is clearly isomorphic to $V$.
	
	In this example, if we consider $V$ as a Hausdorff topological vector space then $[0,\infty)\times V$ becomes a topological exponential vector space with respect to the product topology, where $[0,\infty)$ is equipped with the subspace topology inherited from the real line $\R$.

	Instead of $V$ if we take the trivial vector space $\{\theta\}$ in the above example, then the resulting topological evs is $[0,\infty)\times\{\theta\}$ which can be clearly identified with the half ray $[0,\infty)$ of the real line. Thus, $[0,\infty)$ forms a topological evs over the field $\K$.\qed
	\label{ch1:e:0inf}\end{Ex}

\begin{Def}\cite{mor} A mapping $f:X\to  Y$ ($X,Y$ being two exponential vector spaces over a common field $K$) is called an \emph{order-morphism} if\\
	(i) $f(x+y)=f(x)+f(y)$, $\forall\,x,y\in X$\\
	(ii) $f(\alpha x)=\alpha f(x)$, $\forall\,\alpha\in K$, $\forall\,x\in X$\\
	(iii) $x\leq y$ $(x,y\in X)\Rightarrow f(x)\leq f(y)$\\
	(iv) $p\leq q$ $\big(p,q\in f(X)\big)\Rightarrow f^{-1}(p)\subseteq\downarrow f^{-1}(q)$
	and $f^{-1}(q)\subseteq\uparrow f^{-1}(p)$.
	
	A bijective order-morphism is called an \emph{order-isomorphism}.
	
	If $X$ is an evs over the field $\K$, then any order-morphism $f:X\to[0,\infty)$ is said to be an \textit{order-functional}\index{Order-functional} on $X$.	
	
	\label{mor}\end{Def}

\begin{Def}\cite{evs}
	A property of an evs is called an \textit{evs property} if it remains invariant under order-isomorphism.	
\end{Def}

In this article we have introduced the \textit{line integral} of a bounded function defined on a topological evs. For doing this we have introduced the concept of \textit{bounded primitive evs} and \textit{comparing function}. We have studied several properties of this line integral and shown that the collection of all non-negative line integrable functions form a topological evs. On this topological evs, we have constrcuted an order-functional using the concept of line integral.

\section{Prerequisites}

\begin{Def} \cite{spri} A subset $Y$ of an exponential vector space $X$ is said to be a \emph{sub exponential vector space} 
(\emph{subevs} in short) if $Y$ itself is an exponential vector space with all the compositions of 
$X$ being restricted to $Y$.
\label{d:subevs}\end{Def} 

\begin{Not} \cite{spri} A subset $Y$ of an exponential vector space $X$ over a field $K$ is a sub exponential vector space iff $Y$ satisfies the following:\\ 
(i) $\alpha x+y\in Y,\ \forall\,\alpha\in K$, $\forall\,x,y \in Y$.\\ 
(ii) $Y_{0}\subseteq X_{0}\bigcap Y$, where $Y_0:=\big\{z\in Y:y\nleq z,\forall\,y\in Y\smallsetminus\{z\}\big\}$\\ 
(iii) $\forall\, y\in Y$, $\exists\,p\in Y_{0}$ such that $p\leq y$. 

If $Y$ is a subevs of $X$ then actually $Y_0=X_0\cap Y$, since for any $Y\subseteq X$
we have $X_0\cap Y\subseteq Y_0$.
\label{n:subevs}\end{Not}

\begin{Def}\cite{spri} In an evs $X$, the \textit{primitive} of any $x\in X$ is defined as the set\\
\centerline{$P_x:=\{p\in X_0 : p\leq x\}$.} The axiom $A_6$ of the Definition \ref{d:evs} ensures that the primitive of each element of an evs is nonempty. Also,  $P_{\alpha x}=\alpha P_x, \forall x\in X, \forall \alpha\in \mathbb{K}.$
\end{Def}

\begin{Def}\cite{spri} An evs $X$ is said to be a \emph{single primitive evs} if $P_x$ is a singleton set for each $x\in X.$ Also, in a single primitive evs $X$, $P_{x+y}=P_x+P_y, \forall x, y\in X.$
\end{Def}

\begin{Def} An evs $X$ is said to be \emph{additive primitive} if $P_{x+y}=P_x+P_y, \forall x, y\in X.$ Clearly, a single primitive evs is additive primitive. The property of an evs to be additive primitive is an evs property.
\end{Def}

\begin{Def} \cite{bal}
An element $x$ in an evs $X$ over $\K$ is said to be a \emph{balanced element}\index{Balanced element of an evs} if $\alpha x\leq x, \forall \alpha\in \K$ with $|\alpha|\leq 1$.

An evs $X$ over $\K$ is said to be a \emph{balanced evs}\index{Balanced evs} if each element of $X$ is a balanced element.

The property of an evs to be balanced is an evs property.
\label{ch1:d:balanced}\end{Def}

\begin{Th} {\em\cite{bal}}
If $X$ is a balanced evs over $\K$ then a function $f:X\to  [0,\infty)$ is an order-functional iff it satisfies the following :
\\(i) $f(x+y)=f(x)+f(y)$, $\forall x,y\in X$
\\(ii) $f(\alpha x)=|\alpha| f(x)$, $\forall x\in X$, $\forall \alpha\in\K$
\\(iii) $x\leq y$ $\Longrightarrow$ $f(x)\leq f(y)$, $\forall x,y\in X$.   
\label{ch1:t:of_in_b_evs}\end{Th}

\begin{Def} 
An element $x$ in an evs $X$ over $\K$ is said to be a \emph{convex element}\index{Convex element of an evs} if $(\alpha+\beta)x=\alpha x+\beta x, \forall \alpha, \beta \in\K$ with $\alpha, \beta \geq 0$.

An evs $X$ over $\K$ is said to be \emph{convex}\index{Convex evs} if each element of $X$ is a convex element.

The property of an evs to be convex is an evs property.
\label{ch1:d:convex}\end{Def}

\section{Comparing Function in evs}\markright{Comparing Function in evs}

In this section we shall define comparing function and  discuss its various properties. This concept will be used in Section \ref{s:lint} to define the line integral. Also to define comparing function we need the following concepts.

First of all we recall from functional analysis the definition of \textit{boundedness} of a set in a topological vector space : A subset $A$ in a topological vector space $E$ over the field $\K$ is said to be `\textit{bounded}' if for each neighbourhood $V$ of $\theta$ (the zero element of $E$), $\exists$ a real number $\alpha$ > 0 such that $\mu A \subseteq V$, $\forall \mu \in \mathbb{K}$ with $|\mu|$ $\leq$ $\alpha$.

\begin{Def} A topological evs $X$ over the field $\mathbb{K}$ is said to be a \emph{bounded primitive} evs if for each $x\in X,\ P_x$ is a bounded subset of $X_0$.
\label{ch3:d:bpe}\end{Def}

This definition is meaningful since $X_0$ is a topological vector space, by Remark \ref{ch1:rem:htvs}. Clearly any single primitive topological evs is a bounded primitive evs.

\begin{Th}
The property of an evs to be bounded primitive is an evs property. 
\end{Th}

\begin{proof}
Let $X, Y$ be two order-isomorphic topological evs over the field $\K$ and $\phi:X\to  Y$ be an order-isomorphism. Let $X$ be a bounded primitive evs. Now, for any $y\in Y$, $z\in P_y$ $\Longleftrightarrow z\leq y$ and $z\in Y_0$ $\Longleftrightarrow \phi^{-1}(z)\leq \phi^{-1}(y)$ and $\phi^{-1}(z)\in \phi^{-1}(Y_0)$ [$\because$ $\phi$ is an order-isomorphism]. Let $\phi^{-1}(y)=x$. Since $\phi(X_0)=Y_0$, it follows that $\phi^{-1}(z)\in P_x$ and hence $\phi(P_x)=P_y$.

 Again, $X$ is a topological evs and $Y$ is order-isomorphic to $X$ implies $Y$ is a topological evs under the topology given by: $\big\{\phi(U):U\text{ is an open subset of }X\big\}$ and $\phi:X\to  Y$ is a homeomorphism. 
 
 To prove that $Y$ is bounded primitive let $y\in Y$ and $x=\phi^{-1}(y)$. Then $\phi(P_x)=P_y$. Since $X$ is bounded primitive, $P_x$ is a bounded set in $X_0$. To prove that $P_y$ is bounded in $Y_0$ let $\phi(U)$ be an open nbd. of $\theta_Y$ in $Y$. Then $U$ is an open nbd. of $\theta_X$ in $X$. So there is an $\alpha>0$ such that $\mu P_x\subseteq U$ for all $\mu\in\K$ with $|\mu|\leq\alpha$. Thus $\mu P_y=\mu\phi(P_x)=\phi(\mu P_x)\subseteq\phi(U)$ for all $\mu\in\K$ with $|\mu|\leq\alpha$. This justifies that $P_y$ is bounded in $Y_0$ and hence $Y$ is a bounded primitive evs.
 
 So, the property of an evs to be bounded primitive is an evs property.
\end{proof}

\begin{Def} Let $X$ be a topological evs over the field $\mathbb{K}$ with additive identity $\theta$. For any $x, y\in X$, we define the \emph{comparing spectrum} of $y$ relative to $x$ by\\ \centerline{$\sigma_x(y):=\big\{ \lambda\in\mathbb{K} : \lambda x +p\leq y$ for some $p\in P_y\cup\{\theta\} \big\}$}
Since for any $y\in X$, $\exists$ some $p\in X_0$ such that $p\leq y$, so $\lambda=0$ always belongs to $\sigma_x(y)$, $\forall x,y\in X$. Hence $\sigma_x(y)\neq\emptyset$.	
\label{ch3:d:cs}\end{Def}

\begin{Prop} Let $X$ be a topological evs over the field $\K$ and $x, y\in X.$ Then,
\\(i) $\sigma_x(\theta)=\{0\}$ for any $x\in X\smallsetminus\{\theta\}$ and $\sigma_{\theta}(y)=\K,\forall y\in X$
\\(ii) $\sigma_{x}(y_1)\subseteq\sigma_{x}(y_2)$, $\forall y_1,y_2\in X$ whenever $y_1\leq y_2$
\\(iii) $\sigma_{x_2}(y)\subseteq\sigma_{x_1}(y)$, $\forall x_1,x_2\in X$ whenever $x_1\leq x_2$
\\(iv) $1\notin\sigma_x(y)\cup\sigma_{y}(x)\Longrightarrow x$ and $y$ must be incomparable.
\label{ch3:p:cs}\end{Prop}

\begin{proof} (i) For any $x\in X\smallsetminus\{\theta\}$, $\lambda\in\sigma_x(\theta)$  $\Longrightarrow\lambda x+\theta\leq\theta$ [ $\because$ $P_\theta=\{\theta\}$ as $\theta\in X_0$ ] $\Longrightarrow\lambda x+\theta=\theta$ $\Longrightarrow\lambda x=\theta$ $\Longrightarrow\lambda=0$ [ $\because x\neq\theta$ ]. Hence $\sigma_x(\theta)=\{0\}$, $\forall x\in X\smallsetminus\{\theta\}$.
\\Clearly,  $\lambda\theta+p=p\leq y$ for some $p\in P_y\cup\{\theta\}$, $\forall\lambda\in\K$. Hence $\sigma_{\theta}(y)=\mathbb{K},\forall y\in X.$

(ii) Let $y_1, y_2\in X$ with $y_1\leq y_2$ and $\lambda\in\sigma_x(y_1)$. Therefore, $\lambda x+p\leq y_1\leq y_2$ for some $p\in P_{y_1}\cup \{\theta\}$ $\subseteq P_{y_2}\cup \{\theta\}$ $\Longrightarrow\lambda\in\sigma_x(y_2)$. Hence $\sigma_{x}(y_1)\subseteq\sigma_{x}(y_2)$ whenever $y_1\leq y_2.$

(iii) Let $x_1, x_2\in X$ with $x_1\leq x_2$ and $\lambda\in\sigma_{x_2}(y)$. Therefore, $\lambda x_1+p\leq\lambda x_2+p\leq y$ for some $p\in P_y\cup\{\theta\}$ $\Longrightarrow\lambda\in\sigma_{x_1}(y)$. Hence $\sigma_{x_2}(y)\subseteq\sigma_{x_1}(y)$ whenever $x_1\leq x_2.$

(iv) Let $x,y\in X$ with $x\leq y$. Then, $1x+\theta\leq y$ $\Longrightarrow$ $1\in \sigma_x(y)$. Similarly, $y\leq x\Longrightarrow 1\in\sigma_y(x) $. Hence 1$\notin\sigma_x(y)\cup\sigma_{y}(x)\Longrightarrow x$ and $y$ must be incomparable.
\end{proof}

We recall the following result from the theory of topological vector space:

\begin{Res} A subset $A$ of a topological vector space $E$ over the field $\K$ is bounded iff for any sequence $\{x_n\}_{n\in\N}$ in $A$ and any sequence $\{\lambda_n\}_{n\in\N}$ in $\K$ with $\lambda_n\to0$, $\lambda_nx_n\to\theta$ $\big[\theta$ being the identity of $E\big]$.
\label{ch3:r:bdd}\end{Res} 

\begin{Th} Let $X$ be a topological evs over the field $\K$ and $x, y\in X$ with $x\neq\theta$. If $P_y$ is a bounded subset of $X_0$ then $\sigma_x(y)$ is a bounded subset of $\mathbb{K}$.
\label{ch3:t:bdd}\end{Th}

\begin{proof} If possible, let $\sigma_x(y)$ be an  unbounded subset of $\K$ for some $x, y\in X$ with $x\neq\theta$. So for any $n\in \mathbb{N}$, $\exists\, \lambda_n\in \sigma_x(y)$ such that $|\lambda_n|>n$ $\Longrightarrow$ $|\lambda_n|\to\infty$ as $n\to\infty$ $\Longrightarrow$ $\lambda_n^{-1}\to 0$ as $n\to\infty$. Now, $\lambda_n\in \sigma_x(y)$, $\forall n\in \N$ $\Longrightarrow$ $\exists\, p_n\in P_y\cup\{\theta\}$ such that $\lambda_n x+p_n\leq y$, $\forall n\in \mathbb{N}$ $\Longrightarrow$ $x+\lambda_n^{-1}p_n\leq \lambda_n^{-1}y$, $\forall n\in\mathbb{N}$. Since $P_y$ is a bounded subset of $X_0$, $P_y\cup\{\theta\}$ is also a bounded subset of $X_0$. So by Result \ref{ch3:r:bdd}, $\lambda_n^{-1}p_n\to\theta$. Also, $\lambda_n^{-1}y\to\theta$ as $n\to\infty$, since the scalar multiplication is continuous in $X$. Thus $x\leq\theta$ and hence $x=\theta$, which is a contradiction.
\end{proof}

\begin{Def} Let $X$ be a bounded primitive topological evs over the field $\mathbb{K}$. For any $x\,(\neq\theta)\in X$, the \emph{comparing function} relative to $x$, denoted by $C_x$, is defined as:\\ \centerline{$C_x(y):=\underset{\lambda\in\sigma_x(y)}{\sup}|\lambda|, \forall y\in X.$}
\end{Def}

Since $x\neq\theta$ and each $P_y$ is a bounded set in $X_0$ [ $X$ being a bounded primitive evs ], so by virtue of Theorem \ref{ch3:t:bdd}, $\sigma_x(y)$ is a bounded subset of $\mathbb{K}, \forall y\in X.$ Hence $C_x$ is well-defined $\forall x\neq\theta$.

\begin{Not} Let $X$ be an evs over the field $\K$. For any $p\in X_0$,  $x\in X$ and $\lambda\in\mathbb{K}$, put $x_1=\lambda(x-p)$. Then, $P_{x_{_1}}=\lambda\big\{P_x-\{p\}\big\}$. In fact, for $\lambda\neq0$, $q\in P_{x_1}$ $\Longleftrightarrow$ $q\leq\lambda x-\lambda p$ $\Longleftrightarrow$ $\lambda^{-1}(q+\lambda p)\leq x$ $\Longleftrightarrow$  $\lambda^{-1}(q+\lambda p)\in P_x$ $\Longleftrightarrow$ $q\in\lambda(P_x-\{p\})$. Obviously, the equality holds for $\lambda=0$.
\label{ch3:n:p}\end{Not}

\begin{Res}  Let $X$ be a bounded primitive topological evs over the field $\mathbb{K}$. Then,
\\(i) $C_x$ is a monotone increasing function, $\forall x\in X\smallsetminus\{ \theta \}$.
\\(ii) $\theta\neq x_1\leq x_2$ $\Longrightarrow$ $C_{x_{_2}}(y)\leq C_{x_{_1}}(y)$, $\forall y\in X$.
\\(iii) $C_x(x)=1$, $\forall x\in X\smallsetminus\{ \theta \}$.
\\(iv) If $x\neq \theta$ then $C_x(\alpha y)$ = $|\alpha| C_x(y)$, $\forall \alpha\in \mathbb{K}$, $\forall y\in X$ and hence $C_x:X\to  [0,\infty)$ is a surjection.
\\(v) $C_{\alpha x}(y)$ = $\frac{1}{|\alpha|}C_x(y)$, $\forall\alpha(\neq0)\in\K$, $\forall x(\neq\theta), y\in X$.
\\(vi) $C_x$ is an open map, $\forall x\in X\smallsetminus\{ \theta \}$.
\label{ch3:r:basiccomp}\end{Res}

\begin{proof} (i) Let $y_1,y_2\in X$ with $y_1\leq y_2$. Then, $\sigma_x(y_1)\subseteq\sigma_x(y_2)$ [in view of Proposition \ref{ch3:p:cs} (ii)] $\Longrightarrow$ $C_x(y_1)\leq C_x(y_2)$. Hence $C_x$ is a monotone increasing function, $\forall x\,(\neq\theta)\in X$.

(ii) Let $x_1,x_2\in X$ with $x_1\leq x_2$. Then,  $\sigma_{x_{_2}}(y)\subseteq\sigma_{x_{_1}}(y)$ [in view of Proposition \ref{ch3:p:cs} (iii)] $\Longrightarrow$ $C_{x_{_2}}(y)\leq C_{x_{_1}}(y)$, $\forall y\in X$.

(iii) Let $x\in X\smallsetminus\{\theta\}$. Since $x+\theta\leq x$, $1\in\sigma_x(x)$ $\Longrightarrow$ $1\leq C_x(x)$ $\cdots\cdots$ (1). 
\\If possible, let $C_x(x)>1$. Then, $\exists\, \lambda\in \sigma_x(x)$ such that $1<|\lambda|\leq C_x(x)$. Now, $\lambda\in \sigma_x(x)$ $\Longrightarrow$ $\exists\, p_1\in P_x\cup\{\theta\}$ such that $p_1+\lambda x\leq x$ $\Longrightarrow$ $x\leq \lambda^{-1}(x-p_1)=\lambda^{-1}x-\lambda^{-1}p_1$. 
\\Let $\lambda^{-1}x-\lambda^{-1}p_1$ = $x_1$. Then, $x\leq x_1$ $\Longrightarrow$ $\sigma_x(x)\subseteq\sigma_x(x_1)$ $\Longrightarrow$ $\lambda\in\sigma_x(x_1)$ $\Longrightarrow$ $\lambda x+p\leq x_1$ for some $p\in P_{x_{_1}}\cup\{\theta\}$. 
\\If $p\neq\theta$ then, $ x\leq \lambda^{-1}(x_1-p)$ = $\lambda^{-1}x_1-\lambda^{-1}p$ = $\lambda^{-2}(x-p_1)-\lambda^{-1}p$  [$\because$ $x_1$ = $\lambda^{-1}(x-p_1)$] = $\lambda^{-2}(x-p_1)-\lambda^{-1}(\lambda^{-1}(p'-p_1))$ for some $p'\in P_x$ [ taking $p=\lambda^{-1}(p'-p_1)$ as $p\in P_{x_1}=\lambda^{-1}(P_x-\{p_1\})$ by Note \ref{ch3:n:p} ] = $\lambda^{-2}(x-p_1)-\lambda^{-2}(p'-p_1)$ = $\lambda^{-2}x-\lambda^{-2}p'$. So, $x\leq\lambda^{-2}x-\lambda^{-2}p'$ where, $p'\in P_x$.
\\If $p=\theta$ then, $x\leq \lambda^{-1} x_1$ = $\lambda^{-2}(x-p_1)$ = $\lambda^{-2}x-\lambda^{-2}p_1$ where, $p_1\in P_x\cup\{\theta\}$. 
\\Thus, in any case, $x\leq \lambda^{-2}x-\lambda^{-2}p_2$ for some $p_2\in P_x\cup\{\theta\}$.
\\Similarly, taking $\lambda^{-2}x-\lambda^{-2}p_2=x_2$ we can show, $x\leq\lambda^{-3}x-\lambda^{-3}p_3$ for some $p_3\in P_x\cup\{\theta\}$. Proceeding in this way, we get a sequence $\{p_n\}$ in $P_x\cup\{\theta\}$ such that $x\leq\lambda^{-n}x-\lambda^{-n}p_n$, $\forall n\in \mathbb{N}$ $\cdots\cdots$ (2). Since, $|\lambda^{-1}|<1$ so $\lambda^{-n}\to 0$ as $n\to \infty$. Also, $P_x\cup\{\theta\}$ is a bounded set in $X_0$ [since $X$ is a bounded primitive evs]. Therefore, $\lambda^{-n} x\to \theta$ [since the scalar multiplication is continuous in $X$] and $\lambda^{-n}p_n\to\theta$ as $n\to \infty$ [in view of Result \ref{ch3:r:bdd}]. Therefore, taking limit $n \to\infty$ in (2) we get, $x\leq \theta$ [since the addition is continuous and the partial order is closed in $X$] $\Longrightarrow$ $x=\theta$, which is a contradiction. Therefore, $C_x(x)=1$ [by (1)]. Hence $C_x(x)=1$, $\forall x\in X\smallsetminus\{ \theta \}$.

(iv) Let $\alpha(\neq 0)\in \mathbb{K}$ and $x(\neq\theta)\in X$. Then, $\lambda\in\sigma_x(\alpha y)$ $\Longrightarrow$ $\lambda x+q\leq\alpha y$ for some $q\in P_{\alpha y}\cup\{\theta\}$. If $q\neq\theta$ then, $\lambda x+\alpha p\leq\alpha y$ for some $p\in P_y$ [ $\because P_{\alpha y}=\alpha P_y$ ] $\Longrightarrow$ $\alpha^{-1}(\lambda x+\alpha p)\leq\alpha^{-1}(\alpha y)$ $\Longrightarrow$ $(\alpha^{-1}\lambda)x+p\leq y\Longrightarrow \alpha^{-1}\lambda\in \sigma_x(y)\Longrightarrow |\alpha|^{-1}|\lambda|\leq C_x(y)\Longrightarrow$ $ |\alpha|^{-1}C_x(\alpha y)\leq C_x(y)$ [ taking supremum over all $\lambda\in\sigma_x(\alpha y)$ ] $\Longrightarrow$ $C_x(\alpha y)\leq|\alpha| C_x(y)$. Also, if $q=\theta$ then, $\lambda x\leq \alpha y$ $\Longrightarrow$ $\alpha^{-1}\lambda x\leq y\Longrightarrow \alpha^{-1}\lambda\in \sigma_x(y)$. So proceeding as before we get, $C_x(\alpha y)\leq|\alpha| C_x(y)$ $\cdots\cdots$ (1).
\\Conversely, let $\beta \in \sigma_x(y)$. Then, $\beta x+p\leq y$ for some $p\in P_y\cup\{\theta\}$ $\Longrightarrow$ $(\alpha\beta) x+\alpha p\leq\alpha y$ where, $\alpha p\in P_{\alpha y}\cup\{\theta\}$ $\Longrightarrow$ $\alpha\beta\in\sigma_x(\alpha y)$ $\Longrightarrow$ $|\alpha\beta|\leq C_x(\alpha y)$ $\Longrightarrow$ $|\alpha||\beta|\leq C_x(\alpha y)$ $\Longrightarrow$ $|\alpha| C_x(y)\leq C_x(\alpha y)$ $\cdots\cdots$ (2) [ taking supremum over all $\beta\in\sigma_x(y)$ ]. 
\\So, $C_x(\alpha y)$= $|\alpha| C_x(y)$ [ by (1) \& (2) ]. Clearly, if $\alpha=0$ then also the equality holds [both sides being 0]. Now, $C_x(\alpha x)$ = $|\alpha| C_x(x)$ = $|\alpha|$ [ $\because$ $C_x(x)=1$ by (iii) ]. So for any $\alpha\in(0,\infty)$, $C_x(\alpha x)=\alpha$. Also, $C_x(\theta)=0.$ Hence, $C_x:X\to  [0,\infty)$ is a surjection.

(v) Let  $\alpha(\neq 0)\in \mathbb{K}$ and $x(\neq\theta)\in X$. Then, $\beta\in\sigma_x(y)$ $\Longrightarrow$ $\beta x+p\leq y$ for some $p\in P_y\cup\{\theta\}$ $\Longrightarrow$ $(\alpha^{-1}\beta)\alpha x+p\leq y$ $\Longrightarrow$ $\alpha^{-1}\beta\in \sigma_{\alpha x}(y)$ $\Longrightarrow$ $|\alpha|^{-1}|\beta|\leq C_{\alpha x}(y)$ $\Longrightarrow$ $|\alpha|^{-1}C_x(y)\leq C_{\alpha x}(y)$ $\cdots\cdots$ (1) [ taking supremum over all $\beta\in\sigma_x(y)$ ]. 
\\Conversely, let $\gamma\in\sigma_{\alpha x}(\alpha y)$. So, $\gamma(\alpha x)+q\leq \alpha y$ for some $q\in P_{\alpha y}\cup \{\theta\}$ $\Longrightarrow$ $\alpha^{-1}(\gamma(\alpha x)+q)\leq\alpha^{-1}(\alpha y)$ $\Longrightarrow$ $\gamma x +\alpha^{-1}q\leq y$ where, $\alpha^{-1}q\in\alpha^{-1}\big\{P_{\alpha y}\cup\{\theta\}\big\}$ = $P_y\cup\{\theta\}$ $\Longrightarrow$ $\gamma\in\sigma_x(y)$ $\Longrightarrow$ $|\gamma|\leq C_x(y)$ $\Longrightarrow$ $C_{\alpha x}(\alpha y)\leq C_x(y)$ [ taking supremum over all $\gamma\in\sigma_{\alpha x}(\alpha y)$ ] $\Longrightarrow$
$|\alpha|C_{\alpha x}(y)$ $\leq C_x(y)$ [ by (iv) ] $\Longrightarrow$ $C_{\alpha x}(y)\leq|\alpha|^{-1}C_x(y)$ $\cdots\cdots$ (2).
\\ Hence $C_{\alpha x}(y)=\frac{1}{|\alpha|}C_x(y)$, $\forall\alpha\neq0$, $\forall x(\neq\theta), y\in X$ [ by (1) \& (2) ].

(vi) Since $X$ is a topological evs, the scalar multiplication is continuous in $X$. Hence, any open set $V\subseteq X$ can be expressed as : $V=\underset{y\in V}{\bigcup} S(1, r_y)y$ where, $S(1, r_y)$ denote the open ball in $\mathbb{K}$ centered at $`1$' having radius $r_y>0$, $\forall y \in V$ [ note that $r_y$ depends on $y$, $\forall y\in V$ ]. Now, $C_x(V)=C_x\big(\underset{y\in V}{\bigcup} S(1, r_y)y\big) =\underset{y\in V}{\bigcup}C_x\big( S(1, r_y)y\big)=\underset{y\in V}{\bigcup}\big\{ (1-r_y, 1+r_y)\cap[0, \infty) \big\}C_x(y)$. Clearly, $\big\{ (1-r_y, 1+r_y)\cap[0, \infty) \big\}C_x(y)$ is an open subset of $[0,\infty)$, $\forall y\in V$ $\Longrightarrow$ $C_x(V)$ is also an open subset of $[0, \infty)$. Hence $C_x$ is an open map $\forall x\in X\smallsetminus\{\theta\}$.
\end{proof}

\section{Introduction to the Line Integral}\markright{Introduction to the Line Integral}\label{s:lint}

 In this section we have introduced the concept of line integral in a bounded primitive topological evs $X$ using the comparing function and discussed its general properties. Also, we have derived some necessary and sufficient conditions for a real-valued function bounded along some suitable curve in $X$ to be integrable. We start this section by considering the following definitions:

\begin{Def}
Let $X$ be a topological evs over the field $\K$. Any continuous function $\gamma: [a,b]\to  X$ is called a \emph{curve}\index{Curve in a topological evs} in $X$ [ where $a,b\in\R$ ]. In addition, if $\gamma(a)=\gamma(b)$ then $\gamma$ is called a \emph{closed curve}\index{Closed curve in a topological evs}.
\end{Def}

We know, a topological evs $X$ over the field $\K$ is path connected [since the addition and the scalar multiplication are continuous]. Hence there is a huge collection of curves in $X$.

\begin{Def}
Let $X$ be a bounded primitive topological evs over the field $\K$. A curve $\gamma: [a,b]\to  X$ is called \emph{comparable}\index{Comparable curve in a topological evs} with respect to some $x(\neq\theta)\in X$, if 
\\$$\underset{P\in\mathcal{P}[a,b]}{\sup}\left\{ \sum\limits_{i=1}^{n}\big|C_x(\gamma(t_i))-C_x(\gamma(t_{i-1}))\big| \right\}=\underset{\|P\|\rightarrow0}{\lim}\left\{ \sum\limits_{i=1}^{n}\big|C_x(\gamma(t_i))-C_x(\gamma(t_{i-1}))\big| \right\}<\infty$$
where, $P=\{ a=t_0<t_1<\cdots<t_n=b \}$ is any partition of $[a,b]$, $\mathcal{P}[a,b]:=$ the set of all partitions of $[a,b]$ and $ \|P\|:=\max\big\{(t_i-t_{i-1}):1\leq i\leq n\big
\} $.

Let us denote $C(\gamma,x,P)$ := $ \sum\limits_{i=1}^{n}\big|C_x(\gamma(t_i))-C_x(\gamma(t_{i-1}))\big|$.  Clearly, $C(\gamma,x,P)$ is a non-negative real number which depends on the curve $\gamma$, $x(\neq\theta)\in X$ and the partition $P$ of $[a,b]$.
\end{Def}

\begin{Def}
Let $X$ be a bounded primitive topological evs over the field $\K$ and $\gamma: [a,b]\to  X$ be a curve in $X$, comparable with respect to some $x(\neq\theta)\in X$. We denote the \emph{comparing index}\index{Comparing index of a curve} of $\gamma$ with respect to $x$ by $C(\gamma,x)$ and define it as : 
$$C(\gamma,x) := \underset{\|P\|\rightarrow0}{\lim}\left\{ \sum\limits_{i=1}^{n}\big|C_x(\gamma(t_i))-C_x(\gamma(t_{i-1}))\big| \right\}$$
where, $P=\{ a=t_0<t_1<\cdots<t_n=b \}$ is any partition of $[a,b]$. Since $\gamma$ is a comparable curve with respect to $x$, $C(\gamma,x)$ is a finite non-negative real number which depends on the curve $\gamma$ and $x(\neq\theta)\in X$.

For any curve $\gamma$ comparable with respect to $x(\neq\theta)\in X$, $C(\gamma,x)$ is the total variation of the real-valued function $C_x\circ\gamma$ on $[a,b]$.
\end{Def}

\begin{Res}
	Let $X$ be a bounded primitive topological evs over the field $\K$. Then for any $x\in X\smallsetminus\{\theta\}$, the set of all curves in $X$ comparable with respect to $x$ is an uncountable set.
\end{Res}

\begin{proof}
	Let $X$ be a bounded primitive topological evs over the field $\K$. For any $y\in X\smallsetminus\{\theta\}$, let $\gamma_y:[a, b]\to  X$ $[ a,b \in \R ]$ be defined by: $\gamma_y(t)=ty$, $\forall t\in [a,b]$. Since the scalar multiplication is continuous in $X$ so, $\gamma_y$ is continuous on $[a,b]$ and hence a curve in $X$.
	\\For any $x\in X\smallsetminus\{\theta\}$ and any partition $P=\{ a=t_0<t_1<\cdots<t_n=b \}$ of $[a,b]$,
	\\$C(\gamma_y, x, P)$
	\\$=\sum\limits_{i=1}^{n} \big|C_x(\gamma_y(t_i))-C_x(\gamma_y(t_{i-1})) \big|$
	\\$=\sum\limits_{i=1}^{n} \big|C_x(t_iy)-C_x(t_{i-1}y) \big|$
	\\$=\sum\limits_{i=1}^{n} \big| |t_i| C_x(y)- |t_{i-1}| C_x(y) \big|$
	\\$=C_x(y)\sum\limits_{i=1}^{n} \big| |t_i| - |t_{i-1}|  \big|$ $\cdots\cdots$ (1). 
	\\Now, if $a\geq 0$ then, $\sum\limits_{i=1}^{n} \big| |t_i| - |t_{i-1}|  \big|=\sum\limits_{i=1}^{n} \big| t_i - t_{i-1} \big|=\sum\limits_{i=1}^{n} \big\{ t_i - t_{i-1}  \big\}=b-a$,
	\\also if $b\leq 0$ then,  $\sum\limits_{i=1}^{n} \big| |t_i| - |t_{i-1}|  \big|=\sum\limits_{i=1}^{n} \big\{ |t_{i-1}| - |t_i|  \big\}=|a|-|b|=b-a$.
	\\So, for $a\geq 0$ or $b\leq 0$,  $\sum\limits_{i=1}^{n} \big| |t_i| - |t_{i-1}|  \big|=b-a\Longrightarrow C(\gamma_y, x, P)=C_x(y)(b-a)$ [by (1)].
	\\Hence for $a\geq 0$ or $b\leq 0$, $C(\gamma_y, x)=\underset{\|P\|\to0}{\lim}C(\gamma_y,x, P)=C_x(y)(b-a)<\infty$.
	\\If $0\in (a,b)$ then, $\exists k\in\{0,1,2,...,n-1\}$ such that $t_0, t_1,...,t_k\leq 0$ $\&$ $t_{k+1}, t_{k+2},..., t_n>0$.  \\$\therefore\sum\limits_{i=1}^{n} \big| |t_i| - |t_{i-1}|  \big|$
	\\$=\sum\limits_{i=1}^{k} \big| |t_i| - |t_{i-1}|  \big|+\big| |t_{k+1}| - |t_k|  \big|+\sum\limits_{i=k+2}^{n} \big| |t_i| - |t_{i-1}|  \big|$
	\\$=(t_k-a)+\big| |t_{k+1}| - |t_k|  \big|+(b-t_{k+1})$
	\\$=(t_k-t_{k+1})+\big| |t_{k+1}| - |t_k|  \big|+(b-a)$ $\cdots\cdots$ (2). 
	\\$\therefore C(\gamma_y, x)=\underset{\|P\|\to0}{\lim}C(\gamma_y,x, P)=\underset{\|P\|\to0}{\lim}C_x(y)\big\{(t_k-t_{k+1})+\big| |t_{k+1}| - |t_k|  \big|+(b-a)\big\}$ [by (1) $\&$ (2)] $=C_x(y)(b-a)<\infty$.
	\\Therefore, in any case, $\gamma_y:[a,b]\to  X$ is a comparable curve  having comparing index $C_x(y)(b-a)$ with respect to any $x\in X\smallsetminus\{\theta\}$.
	
	Since $X$ is a topological evs, it is an uncountable set [by Result \ref{resunc}]. Hence the set $\big\{\gamma_y:y\in X\smallsetminus\{\theta\}\big\}$ is an uncountable subset of the set of all curves in $X$ comparable with respect to any $x\in X\smallsetminus\{\theta\}$. So, for any $x\in X\smallsetminus\{\theta\}$, the set of all curves in $X$ comparable with respect to $x$ is an uncountable set.
\end{proof}

\begin{Def}
Let $X$ be a bounded primitive topological evs over the field $\K$ and $\gamma: [a,b]\to  X$ be a curve comparable with respect to some $x(\neq\theta)\in X$. For a function $f:X\to  \R$ which is bounded on the range of $\gamma$ and any partition $P=\{ a=t_0<t_1<\cdots<t_n=b \}$ of $[a,b]$, we define :\\
\centerline{$ S(P,f,\gamma):= \sum\limits_{i=1}^{n}\ f(\gamma(s_i))\big\{C_x(\gamma(t_i))-C_x(\gamma(t_{i-1})) \big\} $}
where, $s_i\in[t_{i-1},t_i]$ are arbitrarily chosen transitory points $\forall i=1,2,\ldots,n$.

If $\underset{\|P\|\rightarrow0}{\lim}S(P,f,\gamma)$ exists finitely and is independent of the choice of transitory points $s_i$ [ $\forall i=1,2,...,n$ ], then $f$ is called \emph{integrable}\index{Integrable function on a comparable curve} on $\gamma$ with respect to $x$. We shall denote this \textit{line integral} by $\displaystyle\int\limits_{\gamma}fdx$ and define it as $\displaystyle\int\limits_{\gamma}fdx:=\underset{\|P\|\rightarrow0}{\lim}S(P,f,\gamma)$.

We shall denote the set of all functions integrable on $\gamma$ with respect to $x$ by the symbol $\mathscr{I}(\gamma;x)$.
\end{Def}

We now show below that this line integral is independent of the domain of the comparable curve $ \gamma $ (since a curve can be traced by different parametrizations).

\begin{Res}
	Let $X$ be a bounded primitive topological evs over the field $\K$ and  $\gamma:[a,b]\rightarrow X$ be a curve comparable with respect to some $x(\neq\theta)\in X$. If $\phi:[c,d]\to [a,b]$ is a strictly increasing, continuous surjection then $\gamma\circ\phi$ is also comparable with respect to the same $x$ $[$where $a, b, c, d\in\R]$.
	\label{ch3:r:compcomp}\end{Res}

\begin{proof}
	Let $P=\{ y_0<y_1<\cdots<y_n \}$ be a partition of $[c,d]$ and $x_i=\phi(y_i)$, $\forall i=0,1,...,n$. Then $Q=\{ x_0<x_1<\cdots<x_n \}$ is a partition of $[a,b]$ and $\phi$ is a homeomorphism [ $\because$ $\phi$ is a strictly increasing, continuous surjection ]. Now,
	\\$\sum\limits_{i=1}^{n} \big| C_x(\gamma(x_i))-C_x(\gamma(x_{i-1})) \big|$ 
	= $\sum\limits_{i=1}^{n} \big| C_x((\gamma\circ\phi)(y_i))-C_x((\gamma\circ\phi)(y_{i-1})) \big|$ and $\|P\|\to0$ $\Longleftrightarrow$ $\|Q\|\to0$ $\cdots\cdots (*)$.
	\\ Since $\gamma$ is comparable with respect to $x$, \\$\underset{Q\in\mathcal{P}[a,b]}{\sup}\left\{ \sum\limits_{i=1}^{n}\big|C_x(\gamma(x_i))-C_x(\gamma(x_{i-1}))\big| \right\}=\underset{\|Q\|\rightarrow0}{\lim}\left\{ \sum\limits_{i=1}^{n}\big|C_x(\gamma(x_i))-C_x(\gamma(x_{i-1}))\big| \right\}<\infty$.\\ Hence 
	$\underset{P\in\mathcal{P}[c,d]}{\sup}\left\{ \sum\limits_{i=1}^{n}\big|C_x((\gamma\circ\phi)(y_i))-C_x((\gamma\circ\phi)(y_{i-1}))\big| \right\}
	\\=\underset{\|P\|\rightarrow0}{\lim}\left\{ \sum\limits_{i=1}^{n}\big|C_x((\gamma\circ\phi)(y_i))-C_x((\gamma\circ\phi)(y_{i-1}))\big| \right\}<\infty$ [by $(*)$] $\Longrightarrow$ $\gamma\circ\phi$ is also comparable with respect to $x$.
\end{proof}

\begin{Th}
	Let $X$ be a bounded primitive topological evs over $\K$ and  $\gamma:[a,b]\rightarrow X$ be a curve comparable with respect to some $x(\neq\theta)\in X$. If $\phi:[c,d]\to [a,b]$ is a strictly increasing, continuous surjection $[$where $a, b, c, d\in\R]$ then $f\in\mathscr{I}(\gamma;x)$ $\Longleftrightarrow$ $f\in\mathscr{I}(\gamma\circ\phi;x)$ and  $\displaystyle\int\limits_{\gamma}fdx$ = $\displaystyle\int\limits_{\gamma\circ\phi}fdx$.
	\label{ch3:t:intcomp}\end{Th}

\begin{proof}
	Since $\gamma$ is comparable with respect to $x$ and $\phi$ is a strictly increasing continuous surjection, $\gamma\circ\phi$ is also comparable with respect to $x$ [ in view of Result \ref{ch3:r:compcomp} ].
	Let $Q=\{ y_0<y_1<\cdots<y_n \}$ be a partition of $[c,d]$ and $x_i=\phi(y_i)$, $\forall i=0,1,2,...,n$. Then $P=\{ x_0<x_1<\cdots<x_n \}$ is a partition of $[a,b]$ and $\phi$ is a homeomorphism [ $\because$ $\phi$ is a strictly increasing, continuous surjection ]. Now,
	\\$S(P,f,\gamma)$
	\\= $\sum\limits_{i=1}^{n} f(\gamma(s_i))\big\{C_x(\gamma(x_i))-C_x(\gamma(x_{i-1})) \big\}$ [ where, $s_i\in[x_{i-1},x_i]$, $\forall i=1,2,...,n$ ]
	\\= $\sum\limits_{i=1}^{n} f((\gamma\circ\phi)(t_i))\big\{C_x((\gamma\circ\phi)(y_i))-C_x((\gamma\circ\phi)(y_{i-1})) \big\}$ [ where, $\phi(t_i)=s_i$ for $t_i\in[y_{i-1},y_i]$, $\forall i=1,2,...,n$ ]
	\\= $S(Q,f,\gamma\circ\phi)$ where $\|P\|\to0$ $\Longleftrightarrow$ $\|Q\|\to0$ $\cdots\cdots (*)$. 
	\\Therefore, $\underset{\|P\|\to0}{\lim}S(P,f,\gamma)$ exists $\Longleftrightarrow$ $\underset{\|Q\|\to0}{\lim}S(Q,f,\gamma\circ\phi)$ exists. i.e. $f\in\mathscr{I}(\gamma;x)$ $\Longleftrightarrow$ $f\in\mathscr{I}(\gamma\circ\phi;x)$. Also,  $\displaystyle\int\limits_{\gamma}fdx$ = $\displaystyle\int\limits_{\gamma\circ\phi}fdx$ [ by $(*)$ ].
\end{proof}

\begin{Rem}
	Given any two compact intervals $[a,b]$ and $[c,d]$, we can always define a strictly increasing, continuous surjection from $[c,d]$ onto $[a,b]$. Hence we can change the parametric interval of a comparable curve $\gamma$ without changing the value of the line integral $\displaystyle\int\limits_{\gamma}fdx$ whenever $f\in\mathscr{I}(\gamma;x)$.
	\label{ch3:rm:parainter}\end{Rem}

\begin{Not}  Let $X$ be a bounded primitive topological evs over the field $\K$ and $\gamma:[a,b]\to X$ be a curve comparable with respect to some $x(\neq\theta)\in X$. For any partition $P$ = $\{ a=t_0<t_1<\cdots<t_n=b \}$ of $[a,b]$ and any function  $f:X\to \mathbb{R}$ bounded on trace$(\gamma)$ [the range of $\gamma$], we shall use the following notations throughout this paper:
\\(i) $\Delta_i:=[t_{i-1}, t_i]$, $\forall i=1,2,...,n$ and we will write $P=\{\Delta_i\}_{i=1}^n$.  
\\(ii) $\Delta\gamma_i :=C_x\big(\gamma(t_i)\big)-C_x\big(\gamma(t_{i-1})\big)$, $\forall \,\,i=1,2,...,n$. 
\\(iii) for any $i\in\{1,2,...,n\}$, $C(\gamma,x,\Delta_i):=\underset{Q\in\mathcal{P}(\Delta_i)}{\sup}\left\{ \sum\limits_{j=1}^{m}\big|C_x(\gamma(s_j))-C_x(\gamma(s_{j-1}))\big| \right\}$ where, $Q=\{s_0<s_1<\cdots<s_m\}\in\mathcal{P}(\Delta_i):=$ the set of all partitions of $\Delta_i$.
\\(iv) $\omega(f, \gamma, \Delta_i)$ := $\displaystyle\sup_{x, y\in\Delta_i}$ $| f(\gamma(x))-f(\gamma(y))|$ = $\displaystyle\sup_{x\in\Delta_i} f(\gamma(x))$ $-$ $\displaystyle\inf_{x\in\Delta_i} f(\gamma(x))$, $\forall i=1,2,...,n$.
\\(v) $\mathcal{P}_\delta(I)$ := the set of all partitions of $I$ having norm < $\delta$ where, $\delta>0$ and $I$ is a compact interval of $\R$.
\\(vi) given any curve $\gamma:I\to  X$, the domain $I$ will represent a compact interval of $\R$ throughout this paper.
\label{ch3:n:symbol}\end{Not}

We shall now discuss some necessary and sufficient conditions for a real valued function $f$ on $X$ to be integrable on a comparable curve $\gamma$. 

\begin{Th}
Let $X$ be a bounded primitive topological evs over the field $\K$ and $\gamma:I\to  X$ be a curve comparable with respect to some $x(\neq\theta)\in X$. Then, a function $f:X\to \mathbb{R}$ [bounded on trace$(\gamma)$] belongs to $\mathscr{I}(\gamma;x)$ iff for any $\epsilon>0$ there exists $\delta>0$ such that $| S(P, f, \gamma)-S(Q, f, \gamma)|<\epsilon$, for all $P, Q\in \mathcal{P}_\delta(I)$  and for any choice of transitory points.
\label{ch3:t:ns1}\end{Th}

\begin{proof} Let $f:X\to \mathbb{R}$ be a function bounded on the range of $\gamma$ with $f\in\mathscr{I}(\gamma;x)$. So,  $\displaystyle\lim_{\|P\|\to0}S(P,f,\gamma)$ exists finitely and is independent of the choice of transitory points. Let $l=\displaystyle\lim_{\|P\|\to0}S(P,f,\gamma)$. Then for any $\epsilon>0$, $\exists$ $\delta>0$ such that $| S(P,f,\gamma)-l|$ $< \frac{\epsilon}{2}$, $\forall\, P\in \mathcal{P}_\delta(I)$. So for any $P, Q\in \mathcal{P}_\delta(I)$,  
$| S(P,f,\gamma)-S(Q,f,\gamma)|$ $\leq$ $| S(P,f,\gamma)-l| + | S(Q,f,\gamma)-l|$ $<\frac{\epsilon}{2}+\frac{\epsilon}{2}=\epsilon$.

Conversely, let the given condition hold and $f:X\to \mathbb{R}$ be a function bounded on the range of $\gamma$. Therefore, for any $n\in\N$, $\exists$ $\delta_n>0$ such that \\$| S(P,f,\gamma)-S(Q,f,\gamma)|$ $<\frac{1}{n}$, $\forall\,P, Q\in \mathcal{P}_{\delta_n}(I)$ $\cdots\cdots$ (1). \\Also, $\exists\, M>0$ such that $|f(\gamma(t))|\leq M$, $\forall t\in I$ $\cdots\cdots$ (2). 
\\Without loss of generality, let $\delta_n\geq\delta_{n+1}$, $\forall n\in\N$. Also, for any $n\in\N$, let\\ \centerline{$K_n:=\overline{\big\{S(P,f,\gamma): P\in\mathcal{P}_{\delta_n}(I)\big\}}$, the closure of the set $\big\{S(P,f,\gamma): P\in\mathcal{P}_{\delta_n}(I)\big\}$ in $\R$.} Then $K_n$ is a non-empty closed subset of $\R$, $\forall n\in \N$. Let $P$ be a partition of $I$ which divides $I$ into the subintervals $\{ \Delta_i: i=1,2,...,n \}$. Then,
\\$| S(P,f,\gamma)|$ = $|\sum\limits_{i=1}^{n}f(\gamma(s_i))\Delta\gamma_i|$ [ where $s_i\in\Delta_i$ is arbitrary transitory point $\forall i=1,2,...,n$] $\leq$ $\sum\limits_{i=1}^{n}| f(\gamma(s_i))|$ $|\Delta\gamma_i|$ 
$\leq$ $M\sum\limits_{i=1}^{n}$ $|\Delta\gamma_i|$ [ by (2) ] $\leq$ $ M\ C(\gamma, x)$ [ where, $C(\gamma, x)$ is the comparing index of $\gamma$ with respect to $x$ ]. So, $K_n$ is bounded and hence a compact subset of $\R$, $\forall n\in\N$. Also, $\delta_n\geq\delta_{n+1}$, $\forall n\in \N$ $\Longrightarrow$ $K_{n+1}\subseteq K_n$, $\forall n\in \N$. So, $\{K_n\}$ is a sequence of nested compact subsets of $\R$. 
Now, \\$\underset{P,Q\in\mathcal{P}_{\delta_n}(I)}{\sup}$ $| S(P,f,\gamma)-S(Q,f,\gamma)|$ $\leq\frac{1}{n}$, $\forall n\in\N$ [by(1)] $\Longrightarrow$ diam$(K_n)$ $\leq\frac{1}{n}$, $\forall n\in\N$ $\cdots\cdots$(3). So, diam$(K_n)\to0$ as $n\to\infty$. Hence by Cantor's Intersection theorem, $\exists\, l\in\R$ such that $\bigcap\limits_{n=1}^\infty$ $K_n$ = $\{l\}$. Let $\epsilon>0$. Then $\exists \ m\in\N$ such that $\frac{1}{m}<\epsilon$. Now, $l\in K_m$ so for any $P\in\mathcal{P}_{\delta_m}(I)$ and any choice of transitory points we have,
\\$| S(P,f,\gamma)-l|$ $\leq$ diam$(K_m)$ $\leq$ $\frac{1}{m}<\epsilon$ [by (3)]. Thus, for an arbitrary $\epsilon>0$, $\exists\, \delta_m>0$ such that $| S(P,f,\gamma)-l|<\epsilon$, for all $P\in \mathcal{P}_{\delta_m}(I)$.
Hence $f\in\mathscr{I}(\gamma;x)$ with $\displaystyle\int\limits_{\gamma} f dx=l$.
\end{proof}

\begin{Rem} In Theorem \ref{ch3:t:ns1}, it is enough to consider any one of $P,Q\in\mathcal{P}_\delta(I)$ to be a refinement of the other as $P,Q\in\mathcal{P}_\delta(I)$ $\Longrightarrow$ $P\cup Q\in\mathcal{P}_\delta(I)$ and 
$| S(P, f, \gamma)-S(Q, f, \gamma)|$ $\leq$ $| S(P, f, \gamma)-S(P\cup Q, f, \gamma)|$ + $| S(Q, f, \gamma)-S(P\cup Q, f, \gamma)|$ for any $\delta>0$.
\label{ch3:rm:ns1}\end{Rem}

\begin{Th}Let $X$ be a bounded primitive topological evs over the field $\K$ and $\gamma:I\to  X$ be a curve comparable with respect to some $x(\neq\theta)\in X$. Then a function $f:X\to \mathbb{R}$ $[$bounded on the range of $\gamma]$ belongs to $\mathscr{I}(\gamma;x)$ iff for any $\epsilon>0$ there exists $\delta>0$ such that  $\sum\limits_{i=1}^{n}\omega(f,\gamma, \Delta_i)C(\gamma,x,\Delta_i)$ $<\epsilon$, for all $P=\{\Delta_i\}_{i=1}^n\in\mathcal{P}_\delta(I)$ i.e. $\underset{\|P\|\rightarrow0}{\lim}\,\sum\limits_{i=1}^{n}\omega(f,\gamma, \Delta_i)C(\gamma,x,\Delta_i)=0$.
\label{ch3:t:ns3}\end{Th}

\begin{proof} Let $f\in\mathscr{I}(\gamma;x)$ with $M$ =  $\underset{t\in I}{\sup}\ | f(\gamma(t))|$. Let $\epsilon>0$ be arbitrary. So, $\exists\ \delta'>0$ such that for any choice of transitory points, \\$| S(P, f, \gamma)-S(Q,f,\gamma)|$ $<\frac{\epsilon}{2}$, $\forall P, Q\in \mathcal{P}_{\delta'}(I)$ $\cdots\cdots$ (1) [ in view of Theorem \ref{ch3:t:ns1} ]. \\Let $S(P, f, \gamma)$ = $\sum\limits_{i=1}^{n}f(\gamma(t_i))$ $\Delta\gamma_i$ and $S(Q, f, \gamma)$ = $\sum\limits_{i=1}^{n}f(\gamma(s_i))$ $\Delta\gamma_i$ where $P$ = $Q$ = $\{\Delta_i\}_{i=1}^n\in \mathcal{P}_{\delta'}(I)$ and $t_i,s_i\in\Delta_i$ are arbitrary transitory points  $\forall\,i=1,2,...,n$. Then,
\\$\left| \sum\limits_{i=1}^{n}f(\gamma(t_i))\Delta\gamma_i - \sum\limits_{i=1}^{n}f(\gamma(s_i))\Delta\gamma_i\right|$ $<\frac{\epsilon}{2}$ [ by (1) ] \\$\Longrightarrow$ $\left|\sum\limits_{i=1}^{n}\big\{f(\gamma(t_i))-f(\gamma(s_i))\big\}\Delta\gamma_i\right|$ $<\frac{\epsilon}{2}$ \\$\Longrightarrow$ $\sum\limits_{i=1}^{n}\big\{f(\gamma(t_i))-f(\gamma(s_i))\big\}$ $\Delta\gamma_i$ $<\frac{\epsilon}{2}$ $\cdots\cdots$ (2).
\\Let $\sigma:=\big\{i\in\{1,2,...,n\}: \Delta\gamma_i \geq 0\big\}$. Then,
\\  $\sum\limits_{i\in\sigma}\big\{f(\gamma(t_i))-f(\gamma(s_i))\big\}$ $|\Delta\gamma_i|$ +  $\sum\limits_{i\notin\sigma}\big\{f(\gamma(s_i))-f(\gamma(t_i))\big\}$ $|\Delta\gamma_i|$ $<\frac{\epsilon}{2}$ [ by (2) ]
\\ $\Longrightarrow$ $\displaystyle\sup_{t_i,s_i\in\Delta_i,\forall i}\left\{  \sum\limits_{i\in\sigma}\big\{f(\gamma(t_i))-f(\gamma(s_i))\big\}|\Delta\gamma_i|+\sum\limits_{i\notin\sigma}\big\{f(\gamma(s_i))-f(\gamma(t_i))\big\}|\Delta\gamma_i|\right\}$ $\leq\frac{\epsilon}{2}$  \\ $[$ $\because$ $t_i,s_i\in\Delta_i$ are arbitrary transitory points $\forall i=1,2,...,n$ ]
\\ $\Longrightarrow$ $\sum\limits_{i=1}^{n}$ $(M_i-m_i)$ $|\Delta\gamma_i|$ $\leq\frac{\epsilon}{2}<\epsilon$ where, $M_i=\displaystyle\sup_{t\in\Delta_i}$ $f(\gamma(t))$, $m_i=\displaystyle\inf_{t\in\Delta_i}$ $f(\gamma(t))$, $\forall\,i=1,2,...,n$
\\ $\Longrightarrow$ $\sum\limits_{i=1}^{n}\omega(f, \gamma, \Delta_i)|\Delta\gamma_i|$ $<\epsilon$, $\forall \,P=\{\Delta_i\}_{i=1}^n\in\mathcal{P}_{\delta'}(I)$ $\cdots\cdots$ (3).
\\Again, since $\gamma$ is a curve comparable with respect to $x$, $C(\gamma,x)$ = $\underset{||P||\rightarrow0}{\lim}C(\gamma,x,P)<\infty$. 
So, for $\epsilon>0$, $\exists$ $\delta''>0$ such that $C(\gamma,x)<C(\gamma,x,P)+\epsilon$, $\forall \,P\in\mathcal{P}_{\delta''}(I)$ $\cdots\cdots$ (4).
\\Let $\delta:=\min\{\delta',\delta''\}$. Then (3) and (4) hold for the same $\delta>0$. 
\\Therefore, for any $P=\{\Delta_i\}_{i=1}^n\in\mathcal{P}_\delta(I)$,
\\$\sum\limits_{i=1}^{n}\omega(f, \gamma, \Delta_i)C(\gamma,x,\Delta_i)$ 
\\= $\sum\limits_{i=1}^{n}\omega(f, \gamma, \Delta_i)\{C(\gamma,x,\Delta_i)-|\Delta\gamma_i|\}$ + $\sum\limits_{i=1}^{n}\omega(f, \gamma, \Delta_i)|\Delta\gamma_i|$
\\$\leq$ $2M$ $\sum\limits_{i=1}^{n}\{C(\gamma,x,\Delta_i)-|\Delta\gamma_i|\}$ + $\sum\limits_{i=1}^{n}\omega(f, \gamma, \Delta_i)|\Delta\gamma_i|$ 
\\$<$ $2M$ $\sum\limits_{i=1}^{n}\{C(\gamma,x,\Delta_i)-|\Delta\gamma_i|\}$ + $\epsilon$ [ by (3) ]
\\ = $2M$ $\{C(\gamma, x)-C(\gamma,x,P)\}$ + $\epsilon$ \big[ $\because$ $\sum\limits_{i=1}^{n}C(\gamma,x,\Delta_i)=C(\gamma, x)$, $\sum\limits_{i=1}^{n}|\Delta\gamma_i|=C(\gamma,x,P)$  \big]
\\$<(2M+1)\epsilon$  [ by (4) ]. 
\\Since $M$ is a finite non-negative number, it follows that $\underset{\|P\|\rightarrow0}{\lim}\,\sum\limits_{i=1}^{n}\omega(f,\gamma, \Delta_i)C(\gamma,x,\Delta_i)=0$.

Conversely, let the given condition hold and $\epsilon>0$ be arbitrary. Therefore, $\exists$ $\delta>0$ such that  $\sum\limits_{i=1}^{n}\omega(f,\gamma, \Delta_i)C(\gamma,x,\Delta_i)$ $<\epsilon$, $\forall P=\{\Delta_i\}_{i=1}^n\in\mathcal{P}_\delta(I)$. Let $P, Q\in \mathcal{P}_\delta(I)$. Without loss of generality, let $Q$ be a refinement of $P$ having one more point than $P$ say, $y$ lying in the first sub-interval $[x_0,x_1]$, where $P=\{x_0<x_1<\cdots<x_n\}=\{\Delta_i\}_{i=1}^n$ (say).
Let 
$S(P,f,\gamma)$ = 
$\sum\limits_{i=1}^{n}$ $f(\gamma(s_i))\Delta\gamma_i$ and $S(Q,f,\gamma)$ = 
$f(\gamma(t_1'))\{C_x(\gamma(y))-C_x(\gamma(x_0))\}$ 
+ $f(\gamma(t_1''))\{C_x(\gamma(x_1))-C_x(\gamma(y))\}$ 
+ $\sum\limits_{i=2}^{n}$ $f(\gamma(t_i))\Delta\gamma_i$ \\where, $t_i,s_i\in\Delta_i$, $\forall\,i=2,3,...,n$, $s_1\in[x_0,x_1]$, $t_1'\in\Delta_1':=[x_0,y]$ and $t_1''\in\Delta_1'':=[y,x_1]$ are arbitrary transitory points. Then, 
\\$| S(Q,f,\gamma)-S(P,f,\gamma)|$ 
\\$\leq$ $\big| f(\gamma(t_1'))\{C_x(\gamma(y))-C_x(\gamma(x_0))\}$ + 
\\$f(\gamma(t_1''))\{C_x(\gamma(x_1))-C_x(\gamma(y))\}$ $-$ $ f(\gamma(s_1))\{C_x(\gamma(x_1))-C_x(\gamma(x_0))\}\big|$ +
\\$\sum\limits_{i=2}^{n}$ $| f(\gamma(t_i))-f(\gamma(s_i))|$ $|\Delta\gamma_i|$
\\\\= $\big| \{f(\gamma(t_1'))-f(\gamma(s_1))\}\{C_x(\gamma(y))-C_x(\gamma(x_0))\}$ + 
\\$\{f(\gamma(t_1''))-f(\gamma(s_1))\}\{C_x(\gamma(x_1))-C_x(\gamma(y))\} \big|$ +
$\sum\limits_{i=2}^{n}$ $| f(\gamma(t_i))-f(\gamma(s_i))|$ $|\Delta\gamma_i|$
\\\\ $\leq| f(\gamma(t_1'))-f(\gamma(s_1))|\,|C_x(\gamma(y))-C_x(\gamma(x_0))|$ + 
\\$|f(\gamma(t_1''))-f(\gamma(s_1))|\,|C_x(\gamma(x_1))-C_x(\gamma(y)) |$ +
$\sum\limits_{i=2}^{n}$ $| f(\gamma(t_i))-f(\gamma(s_i))|$ $|\Delta\gamma_i|$
\\\\$\leq$ $\omega(f,\gamma,\Delta_1)|C_x(\gamma(y))-C_x(\gamma(x_0))|$ + $\omega(f,\gamma,\Delta_1)|C_x(\gamma(x_1))-C_x(\gamma(y))|$ +\\
$\sum\limits_{i=2}^{n}\omega(f, \gamma, \Delta_i)C(\gamma,x,\Delta_i)$
\\\\= $\omega(f,\gamma,\Delta_1)\big\{|C_x(\gamma(y))-C_x(\gamma(x_0))| +|C_x(\gamma(x_1))-C_x(\gamma(y))|\big \} $ +\\
$\sum\limits_{i=2}^{n}\omega(f, \gamma, \Delta_i)C(\gamma,x,\Delta_i)$
\\\\$\leq\omega(f, \gamma, \Delta_1)C(\gamma,x,\Delta_1)$ + $\sum\limits_{i=2}^{n}\omega(f, \gamma, \Delta_i)C(\gamma,x,\Delta_i)$
\\$<\epsilon$   [ by the given condition as  $P\in\mathcal{P}_\delta(I)$ ].
\\Similarly, we can show $| S(Q,f,\gamma)-S(P,f,\gamma)|<\epsilon$ when $Q$ contains finitely many more points than $P$. Hence $f\in\mathscr{I}(\gamma;x)$ [ in view of Remark \ref{ch3:rm:ns1} ].
\end{proof}

\begin{Th}
	Let $X$ be a bounded primitive topological evs over the field $\K$ and $\gamma:I\to  X$ be a curve comparable with respect to some $x(\neq\theta)\in X$. Then, every real valued continuous function $ f $ on $ X $ is integrable on $ \gamma $ with respect to $ x $.
\end{Th}

\begin{proof}
Since $ f $	 is continuous on $ X $, $ f\circ\gamma $ is uniformly continuous on the compact interval $ I$. So for any $ \epsilon>0 $, $ \exists\,\delta>0 $ such that $ |f(\gamma (s))-f(\gamma (t))|<\frac{\epsilon}{2} $ whenever $ |s-t|<\delta $ with $s, t\in I$. Let $ P=\{\Delta_i\}_{i=1}^n\in\mathcal{P}_\delta(I)$. Then $ \omega(f,\gamma,\Delta_i)<\epsilon,\ \forall\,i=1,2,\ldots,n $. So $\sum\limits_{i=1}^{n}\omega(f,\gamma, \Delta_i)C(\gamma,x,\Delta_i)<\sum\limits_{i=1}^{n}\epsilon\, C(\gamma,x,\Delta_i)=\epsilon\, C(\gamma,x)$. Since $ \gamma $ is a curve comparable with respect to $ x$, we have $ C(\gamma,x)<\infty $. Consequently $ f\in\mathscr{I}(\gamma;x) $ [by Theorem \ref{ch3:t:ns3}].
\end{proof}

We now discuss some properties of the line integral :

\begin{Prop}  Let $X$ be a bounded primitive topological evs over the field $\K$ and $\gamma:I\to  X$ be a curve comparable with respect to some $x(\neq\theta)\in X$. Then,
\\{\em(i)}  $f,g\in \mathscr{I}(\gamma;x)$ $\Longrightarrow$ $\alpha f+ \beta g\in \mathscr{I}(\gamma;x)$, $\forall \alpha,\beta\in\R$. Moreover, $\displaystyle\int\limits_{\gamma}(\alpha f+ \beta g)dx=\alpha\int\limits_{\gamma}f dx + \beta\int\limits_{\gamma} g dx$.
\\{\em(ii)} if $f \in \mathscr{I}(\gamma;x)$ is an order-functional on $X$, then $f\in \mathscr{I}(\alpha\gamma;x)$, $\forall\alpha\in \K$. Moreover, $\displaystyle\int\limits_{\alpha\gamma} f dx=|\alpha|^2\displaystyle\int\limits_{\gamma} f dx$.
\\{\em(iii)} $f \in \mathscr{I}(\gamma;x)$ $\Longrightarrow$ $\exists\,M>0$ such that $\displaystyle\Bigg|\,\int\limits_{\gamma}f dx\Bigg|\leq M\, C(\gamma, x)$.
\\{\em(iv)}  $f,g\in \mathscr{I}(\gamma;x)$ $\Longrightarrow$ $fg\in\mathscr{I}(\gamma;x)$ where, $(fg)(x):=f(x)g(x)$, $\forall x\in X$.
\label{p:prop}\end{Prop}

\begin{proof} (i) Let $f,g\in \mathscr{I}(\gamma;x)$ and $\alpha, \beta\in\R$. For any partition $P=\{\Delta_i\}_{i=1}^n$ of $I$ and arbitrary transitory points $s_i\in \Delta_i$, $\forall\, i=1,2,...,n$, we get,
\\$S(P,\alpha f + \beta g,\gamma)$ 
\\= $\sum\limits_{i=1}^{n}(\alpha f+\beta g)(\gamma(s_i))$ $\Delta\gamma_i$ 
\\=  $\sum\limits_{i=1}^{n}\big\{  (\alpha f)(\gamma(s_i))+(\beta g)(\gamma(s_i))\big\}$ $\Delta\gamma_i$
\\=  $\sum\limits_{i=1}^{n}\big\{  \alpha f(\gamma(s_i))+\beta g(\gamma(s_i))\big\}$ $\Delta\gamma_i$
\\ = $ \alpha \sum\limits_{i=1}^{n}f(\gamma(s_i))$ $\Delta\gamma_i$ + $ \beta $ $\sum\limits_{i=1}^{n}g(\gamma(s_i))$ $\Delta\gamma_i$ 
\\= $ \alpha $ $S(P,f,\gamma)$ + $ \beta $ $S(P,g,\gamma)$ $\cdots\cdots$ (1). 
Since $f,\,g\in\mathscr{I}(\gamma;x)$, both $\underset{\|P\|\to0}{\lim}$ $S(P,f,\gamma)$, $\underset{\|P\|\to0}{\lim}$ $S(P,g,\gamma)$ exist finitely $\Longrightarrow$ $\underset{\|P\|\to0}{\lim}$ $S(P,\alpha f+\beta g,\gamma)$ exists finitely [ by (1) ]. Hence $\alpha f+ \beta g\in \mathscr{I}(\gamma;x)$.
Also, 
$\underset{\|P\|\to0}{\lim}$ $S(P,\alpha f+\beta g,\gamma)=\alpha\underset{\|P\|\to0}{\lim}$ $S(P,f,\gamma)+\beta\underset{\|P\|\to0}{\lim}$ $S(P,g,\gamma)$ $\Longrightarrow$ $\displaystyle\int\limits_{\gamma}(\alpha f+ \beta g)dx$ = $\alpha\displaystyle\int\limits_{\gamma}f dx$ + $\beta\displaystyle\int\limits_{\gamma} g dx$.\\

(ii) Let $\gamma:I\to  X$ be a curve comparable with respect to some $x(\neq\theta)\in X$. Then for any $\alpha\in\K$, the function $\alpha\gamma:I\to  X$ defined by : $(\alpha\gamma)(t):=\alpha(\gamma(t))$, $\forall t\in I$, is continuous [ $\because$ $\gamma$ is so and the scalar multiplication is continuous in $X$ ] and hence a curve in $X$. Also, for any partition $P=\{ t_0<t_1<\cdots<t_n \}$ of $I$, 
\\$C(\alpha\gamma,x, P)$ 
\\= $\sum\limits_{i=1}^{n}\big|C_x((\alpha\gamma)(t_i))-C_x((\alpha\gamma)(t_{i-1}))\big|$
\\ = $ \sum\limits_{i=1}^{n}\big||\alpha| C_x(\gamma(t_i))-|\alpha| C_x(\gamma(t_{i-1}))\big|$ [ in view of Result \ref{ch3:r:basiccomp} (iv) ]
\\= $|\alpha| C(\gamma,x, P)$.
\\ Hence $\alpha\gamma$ is also comparable with respect to $x$. Now, for any partition $P=\{\Delta_i\}_{i=1}^n$ of $I$ and arbitrary transitory points $s_i\in \Delta_i$, $\forall\, i=1,2,...,n$, we get, \\$S(P,f,\alpha\gamma)$
\\= $\sum\limits_{i=1}^{n}f\big((\alpha\gamma)(s_i)\big)\Big\{C_x\big((\alpha\gamma)(t_i)\big)-C_x\big((\alpha\gamma)(t_{i-1})\big)\Big\}$
\\= $\sum\limits_{i=1}^{n}| \alpha| f\big(\gamma(s_i)\big)\Big\{| \alpha| C_x\big(\gamma(t_i)\big)-| \alpha| C_x\big(\gamma(t_{i-1})\big)\Big\}$ [ $\because$ $f$ is an order-functional on $X$]
\\= $| \alpha|^2$ $\sum\limits_{i=1}^{n}f\big(\gamma(s_i)\big)\Big\{C_x\big(\gamma(t_i)\big)-C_x\big(\gamma(t_{i-1})\big)\Big\}$
\\ = $| \alpha|^2$ $S(P,f,\gamma)$ $\cdots\cdots$ (1).
\\  Since $f\in\mathscr{I}(\gamma;x)$, $\underset{\|P\|\to0}{\lim}$ $S(P,f,\gamma)$ exists finitely $\Longrightarrow$ $| \alpha|^2\underset{\|P\|\to0}{\lim}$ $S(P,f,\gamma)$ exists finitely $\Longrightarrow$ $\underset{\|P\|\to0}{\lim}$ $S(P,f,\alpha\gamma)$ exists finitely $\Longrightarrow$ $f \in \mathscr{I}(\alpha\gamma;x)$. Also, $\displaystyle\int\limits_{\alpha\gamma} f dx=|\alpha|^2\int\limits_{\gamma} f dx$ [by (1)].
\\

(iii)  Let $f \in \mathscr{I}(\gamma;x)$. Then, $f$ is bounded on $\gamma$ $\Longrightarrow$ $\exists$ $M>0$ such that $|f(\gamma(t))|$ $\leq M$, $\forall\, t\in I$ $\cdots\cdots$ (1). Now, for any partition $P=\{ t_0<t_1<\cdots<t_n \}$ of $I$ and any choice of transitory points $s_i\in [t_{i-1},t_i]$, $\forall\, i=1,2,...,n$, we get,
\\$\displaystyle\left|\int\limits_{\gamma}f dx\right|$ = $\left|\underset{\|P\|\to0}{\lim}S(P,f,\gamma)\right|$ = $\left|\underset{\|P\|\to0}{\lim}\sum\limits_{i=1}^{n}f(\gamma(s_i))\Delta\gamma_i\right|$ $\leq$ $\underset{\|P\|\to0}{\lim}\sum\limits_{i=1}^{n}| f(\gamma(s_i))|$ $|\Delta\gamma_i|$ 
\\$\leq$ $M\underset{\|P\|\to0}{\lim}\sum\limits_{i=1}^{n}$ $|\Delta\gamma_i|$ [ by (1) ] = $ M\, C(\gamma, x)$. 
\\

(iv) Let $f,g \in \mathscr{I}(\gamma;x)$. Then, $f$ and $g$ are bounded on $\gamma$ $\Longrightarrow$ $\exists$ $M_1,M_2>0$ such that $| f(\gamma(t))|$ $\leq M_1$ and $| g(\gamma(t))|$ $\leq M_2$, $\forall\, t\in I$ $\cdots\cdots$ (1).
\\For any $t,s\in I$ we have,
$|(fg)(\gamma(t))-(fg)(\gamma(s))|$ 
\\= $\big|f(\gamma(t))g(\gamma(t))-f(\gamma(s))g(\gamma(s))\big|$ 
\\= $\big|f(\gamma(t))\{ g(\gamma(t))-g(\gamma(s)) \}+g(\gamma(s))\{ f(\gamma(t))-f(\gamma(s)) \}\big|$
\\$\leq$ $|f(\gamma(t))|\,\big|\{ g(\gamma(t))-g(\gamma(s)) \}\big|+|g(\gamma(s))|\,\big|\{ f(\gamma(t))-f(\gamma(s)) \}\big|$
\\$\leq$ $M_1$ $\big|g(\gamma(t))-g(\gamma(s))\big|$ + $M_2$ $\big|f(\gamma(t))-f(\gamma(s))\big|$ $\cdots\cdots$ (2).
\\Now, let $P=\{\Delta_i\}_{i=1}^n$ be any partition of $I$ and $t_i,s_i\in \Delta_i$ be arbitrary transitory points, $\forall\, i=1,2,...,n$. Then by (2) we have,
\\$|(fg)(\gamma(t_i))-(fg)(\gamma(s_i))|$ 
$\leq$ $M_1$ $\big|g(\gamma(t_i))-g(\gamma(s_i))\big|+M_2$ $\big|f(\gamma(t_i))-f(\gamma(s_i))\big|$, $\forall\, i=1,2,...,n$ 
\\$\Longrightarrow$ $\omega(fg,\gamma,\Delta_i)$ $\leq$ $M_1\,\omega(g,\gamma,\Delta_i)$ + $M_2\,\omega(f,\gamma,\Delta_i)$, $\forall\, i=1,2,...,n$
\\$\Longrightarrow$ $\omega(fg,\gamma,\Delta_i)C(\gamma,x,\Delta_i)$ $\leq$ $M_1\,\omega(g,\gamma,\Delta_i)C(\gamma,x,\Delta_i)$ + $M_2\,\omega(f,\gamma,\Delta_i)C(\gamma,x,\Delta_i)$, $\forall\, i=1,2,...,n$ \big[ $\because$ $C(\gamma,x,\Delta_i)\geq0$, $\forall\, i=1,2,...,n$ \big]
\\$\Longrightarrow$ $0\leq$ $\sum\limits_{i=1}^{n}\omega(fg,\gamma,\Delta_i)C(\gamma,x,\Delta_i)$ \\$\leq$ $M_1\,\sum\limits_{i=1}^{n}\omega(g,\gamma,\Delta_i)C(\gamma,x,\Delta_i)$ + $M_2\,\sum\limits_{i=1}^{n}\omega(f,\gamma,\Delta_i)C(\gamma,x,\Delta_i)$ $\cdots\cdots$ (3).
\\ Now, $f,g \in \mathscr{I}(\gamma;x)$. So, \\$\underset{||P||\rightarrow0}{\lim}\,\sum\limits_{i=1}^{n}\omega(f,\gamma, \Delta_i)C(\gamma,x,\Delta_i)=0=\underset{||P||\rightarrow0}{\lim}\,\sum\limits_{i=1}^{n}\omega(g,\gamma, \Delta_i)C(\gamma,x,\Delta_i)$ 
[ in view of Theorem \ref{ch3:t:ns3} ] $\Longrightarrow$ $\underset{||P||\rightarrow0}{\lim}\,\sum\limits_{i=1}^{n}\omega(fg,\gamma, \Delta_i)C(\gamma,x,\Delta_i)=0$ [ by (3) ]. Hence $fg\in\mathscr{I}(\gamma;x)$ [by Theorem \ref{ch3:t:ns3}].
\end{proof}

We now illustrate an example as follows :

\begin{Ex} Consider the bounded primitive topological evs $X=[0,\infty)$ over the field $\K$. Let $\gamma:[a,b]\to  X$ be defined by: $\gamma(t)$ = $t$, $\forall\,t\in[a,b]$ where, $a\geq0$. Also, let $x=1\in X$. Then $C_x: X\to  [0,\infty)$ is given by : $C_x(y)=\frac{y}{x}$= $y$, $\forall\,y\in X$ [ described in \cite{bal} ]. For any partition $P=\{ t_0<t_1<\cdots<t_n \}$ of $[a,b]$ we have,
\\$C(\gamma,x,P)$ = $\displaystyle\sum_{i=1}^{n}\big|C_x\big(\gamma(t_i)\big)-C_x\big(\gamma(t_{i-1})\big)\big|$ = $\displaystyle\sum_{i=1}^{n}\big|\gamma(t_i)-\gamma(t_{i-1})\big|$ = $\displaystyle\sum_{i=1}^{n}|t_i-t_{i-1}|$ = $b-a$ $\Longrightarrow$ $\underset{P\in\mathcal{P}[a,b]}{\sup}C(\gamma,x,P)$ = $\underset{||P||\rightarrow0}{\lim}C(\gamma,x,P)$ = $b-a$, which is a finite number.
Hence $\gamma$ is a curve comparable with respect to $x$ with comparing index $b-a$. 
\\Let $f:X\to \R$ be defined by $f(y)=y$, $\forall\,y\in X$. Then, $|f(\gamma(t))|$ = $|\gamma(t)|$ = $|t|\leq b$, $\forall t\in [a,b]$ [ $\because$ $b\geq0$ ]. So, $f$ is bounded on $\gamma$. 
Let $\epsilon>0$ be arbitrary and put $\delta=\frac{\epsilon}{(4b-a)}$ $\cdots\cdots$ (1). Then, $\delta>0$. Again, let $P=\{a=x_0<x_1<\cdots<x_n=b\}$ be any partition of $[a,b]$ and $Q$ be another partition of $[a,b]$ having one more point than $P$, say `$y$' . Without loss of generality let $x_0<y<x_1$. Let us choose arbitrary transitory points $t_i,s_i\in[x_{i-1},x_i]$, $\forall i=2,3,...,n$, $s_1\in[x_0,x_1]$, $t_1'\in[x_0,y]$ and $t_1''\in[y,x_1]$ to construct the following sum:
\\$S(P,f,\gamma)$ = $\sum\limits_{i=1}^{n}f\big(\gamma(s_i)\big)\Big\{C_x\big(\gamma(x_i)\big)-C_x\big(\gamma(x_{i-1})\big)\Big\}$ = $\sum\limits_{i=1}^{n}s_i\{x_i-x_{i-1}\}$,  \\$S(Q,f,\gamma)$ = $f(\gamma(t_1')))\Big\{C_x\big(\gamma(y)\big)-C_x\big(\gamma(x_0)\big)\Big\}$ + $f(\gamma(t_1'')))\Big\{C_x\big(\gamma(x_1)\big)-C_x\big(\gamma(y)\big)\Big\}$ + $\sum\limits_{i=2}^{n}f\big(\gamma(t_i)\big)\Big\{C_x\big(\gamma(x_i)\big)-C_x\big(\gamma(x_{i-1})\big)\Big\}$ = $t_1'(y-x_0)+t_1''(x_1-y)+\sum\limits_{i=2}^{n}\{t_i(x_i-x_{i-1})\}$.
\\\\$\therefore$ $| S(Q,f,\gamma)-S(P,f,\gamma)|$ 
\\= $\big| t_1'(y-x_0)+t_1''(x_1-y)+\sum\limits_{i=2}^{n}\{t_i(x_i-x_{i-1})\} - s_1(x_1-x_0)-\sum\limits_{i=2}^{n}\{s_i(x_i-x_{i-1})\}\big|$
\\= $\big| t_1'(y-x_0)+t_1''(x_1-y)- s_1(x_1-x_0)+\sum\limits_{i=2}^{n}\{(t_i-s_i) (x_i-x_{i-1})\}\big|$
\\ $\leq$ $| s_1-t_1'| | x_0 |$ + $| t_1'-t_1''| | y |$ + $| t_1''-s_1| | x_1 |$ + $\sum\limits_{i=2}^{n}\{| t_i-s_i| | x_i-x_{i-1}|\}$
\\ $\leq$  $\|P\|$ $(| x_0|+| y|+| x_1|)$ + $\|P\|$ $\sum\limits_{i=2}^{n}| x_i-x_{i-1}|\}$
\\ $<\|P\|\big(b-a+3| b|\big)\\=\|P\|(4b-a)$
\\ $<\epsilon$    whenever, $\|P\|, \,\|Q\|<\delta$ [ by (1) ].
\\Similarly, we can show $| S(Q,f,\gamma)-S(P,f,\gamma)|<\epsilon$ when $Q$ contains finitely many more points than $P$ with $\|P\|, \,\|Q\|<\delta$.
\\Hence $f \in \mathscr{I}(\gamma;x)$ [ in view of Remark \ref{ch3:rm:ns1} ].
\\Again, for  any partition $P=\{a=x_0<x_1<\cdots<x_n=b\}$ of $[a,b]$ 
let, \\$S_1$ := $S(P,f,\gamma)$ = $\sum\limits_{i=1}^{n}f\big(\gamma(x_i)\big)\Big\{C_x\big(\gamma(x_i)\big)-C_x\big(\gamma(x_{i-1})\big)\Big\}$ = $\sum\limits_{i=1}^{n}\{x_i^2-x_i\,x_{i-1}\}$ [ taking transitory points $s_i=x_i$, $\forall\,i=1,2,...,n$ ] and
\\ $S_2$ := $S(P,f,\gamma)$ = $\sum\limits_{i=1}^{n}f\big(\gamma(x_{i-1})\big)\Big\{C_x\big(\gamma(x_i)\big)-C_x\big(\gamma(x_{i-1})\big)\Big\}$ = $\sum\limits_{i=1}^{n}\{x_i\,x_{i-1}-x_{i-1}^2\}$ [ taking transitory points $s_i=x_{i-1}$, $\forall\,i=1,2,...,n$ ]. 
\\$\therefore$ $S_1+S_2$ = $\sum\limits_{i=1}^{n}\{x_i^2-x_{i-1}^2\}$ = ($b^2-a^2$) $\cdots\cdots$ (2). 
\\Since $f \in \mathscr{I}(\gamma;x)$, $\underset{\|P\|\to0}{\lim} S_1$ = $\displaystyle\int\limits_{\gamma}fdx$ =  $\underset{\|P\|\to0}{\lim} S_2$ [ $\because$ the value of the line integral is independent of the choice of transitory points ]. Hence  $\displaystyle\int\limits_{\gamma}fdx$ = $\frac{1}{2}(b^2-a^2)$ [by (2)].
\label{ch3:e:1}\end{Ex}

\begin{Th}Let $X$ be a bounded primitive topological evs over the field $\K$ and  $\gamma:I\to  X$ be a curve comparable with respect to some $x(\neq\theta)\in X$. Then, $f \in \mathscr{I}(\gamma;x)$ $\Longrightarrow$ $f \in \mathscr{I}(\gamma';x)$, where $ \gamma'=\gamma\big|_{I'} $ for any  compact  subinterval $I'\subseteq I$.
\label{ch3:t:sub}\end{Th}

\begin{proof} Let $f:X\to \R$ be a function bounded on $\gamma$ such that $f \in \mathscr{I} (\gamma;x)$ and $I'=[c,d]\subseteq I=[a,b]$ (say). So,  for any $\epsilon>0$, $\exists$ $\delta>0$ such that $\sum\limits_{i=1}^{n}\omega(f, \gamma, \Delta_i)C(\gamma,x,\Delta_i)$ $<\epsilon$, $\forall \,P=\{\Delta_i\}_{i=1}^n\in\mathcal{P}_\delta(I)$ $\cdots\cdots$ (1) [ in view of Theorem \ref{ch3:t:ns3} ] . Let $Q\in\mathcal{P}_\delta(I')$ and $P_1, P_2$ be two partitions of $[a,c]$ and $[d,b]$ respectively such that $\|P_1\|$, $\|P_2\|<\delta$ [ If $a=c$ or $b=d$ then no need to consider $P_1$ or $P_2$ respectively ]. Let $P=Q\cup P_1\cup P_2$. Then $P\in\mathcal{P}_\delta(I)$. Also let
\begin{align*}
& \ P=\{ a=t_0<t_1<\cdots<t_n=b \},
P_1= \{ a=t_0<t_1<\cdots<t_{n_1}=c \}, \\
& Q= \{ c=t_{n_1}<t_{n_1+1}<\cdots<t_{n_2}=d \},
 P_2= \{ d=t_{n_2}<t_{n_2+1}<\cdots<t_n=b\} \\
 &\text{ where,  } 0\leq n_1<n_2\leq n.
\end{align*}
Then, $\sum\limits_{i=1}^{n}\omega(f, \gamma, \Delta_i)$ = $\sum\limits_{i=1}^{n_1}\omega(f, \gamma, \Delta_i)$ + $\sum\limits_{i=n_1+1}^{n_2}\omega(f, \gamma, \Delta_i)$ + $\sum\limits_{i=n_2+1}^{n}\omega(f, \gamma, \Delta_i)$
\\$\Longrightarrow$ $\sum\limits_{i=1}^{n}\omega(f, \gamma, \Delta_i)C(\gamma,x,\Delta_i)$ = $\sum\limits_{i=1}^{n_1}\omega(f, \gamma, \Delta_i)C(\gamma,x,\Delta_i)$ + $\sum\limits_{i=n_1+1}^{n_2}\omega(f, \gamma, \Delta_i)C(\gamma,x,\Delta_i)$\\ + $\sum\limits_{i=n_2+1}^{n}\omega(f, \gamma, \Delta_i)C(\gamma,x,\Delta_i)<\epsilon$ [ by (1) as $P\in\mathcal{P}_\delta(I) $ ]
\\$\Longrightarrow$ $\sum\limits_{i=n_1}^{n_2}\omega(f, \gamma, \Delta_i)C(\gamma,x,\Delta_i)<\epsilon$
where, $Q=\{\Delta_i\}_{i=n_1}^{n_2}\in\mathcal{P}_\delta(I')$ is arbitrary. 
\\Hence $f \in \mathscr{I}(\gamma';x)$ [ in view of Theorem \ref{ch3:t:ns3} ].
\end{proof}

\begin{Cor} Let $X$ be a bounded primitive topological evs over the field $\K$ and  $\gamma:[a,b]\to  X$ be a curve comparable with respect to some $x(\neq\theta)\in X$. Then, $f \in \mathscr{I}(\gamma;x)$ $\Longrightarrow$ $f \in \mathscr{I}(\gamma';x)$ and $\mathscr{I}(\gamma'';x)$ both where, $\gamma'=\gamma\big|_{[a,c]}$ and  $\gamma''=\gamma\big|_{[c,b]}$ for some $c\in (a,b)$. Moreover, $\displaystyle\int\limits_{\gamma}fdx$ = $\displaystyle\int\limits_{\gamma'}fdx$ + $\displaystyle\int\limits_{\gamma''}fdx$.
\label{ch3:c:sub}\end{Cor}

\begin{proof} Since $[a,c], [c, b]\subseteq [a,b]$, $f \in \mathscr{I} (\gamma;x)$ $\Longrightarrow$ $f \in \mathscr{I} (\gamma';x)$ and $\mathscr{I} (\gamma'';x)$ both [ in view of Theorem \ref{ch3:t:sub} ]. Now, for any partition $P_1=\{a=t_0<t_1<\cdots<t_k=c\}$ of $[a,c]$ and  $P_2=\{c=t_k<t_{k+1}<\cdots<t_n=b\}$ of $[c,b]$, $P=P_1\cup P_2$ is a partition of $[a,b]$ such that 
\\$S(P,f,\gamma)$ 
\\= $\sum\limits_{i=1}^{n}f(\gamma(s_i))\Delta\gamma_i$ 
\\= $\sum\limits_{i=1}^{k}f(\gamma(s_i))\Delta\gamma_i$ + $\sum\limits_{i=k+1}^{n}f(\gamma(s_i))\Delta\gamma_i$ 
\\= $S(P_1,f,\gamma')$ + $S(P_2,f,\gamma'')$ where, $s_i\in\Delta_i$ are arbitrary transitory points $\forall\, i=1,2,...,n$. Also, $\|P\|\rightarrow0$ $\Longleftrightarrow$ $\|P_1\|\rightarrow0$ \& $\|P_2\|\rightarrow0$. Hence $\underset{\|P\|\to0}{\lim}S(P,f,\gamma)$ = $\underset{\|P_1\|\to0}{\lim}S(P_1,f,\gamma')$ + $\underset{\|P_2\|\to0}{\lim}S(P_2,f,\gamma'')$ $\Longrightarrow$ $\displaystyle\int\limits_{\gamma}fdx$ = $\displaystyle\int\limits_{\gamma'}fdx$ + $\displaystyle\int\limits_{\gamma''}fdx$.
\end{proof}

\begin{Th}Let $X$ be a bounded primitive topological evs over the field $\K$ and  $\gamma:I\to  X$ be a curve comparable with respect to some $x(\neq\theta)\in X$. Then, $f\in\mathscr{I}(\gamma;x)$ $\Longrightarrow$ $\varphi\circ f\in\mathscr{I}(\gamma;x)$ where, $\varphi$ is a continuous real valued function on the interval $J=\big[\displaystyle\inf_{t\in I}f(\gamma(t)), \displaystyle\sup_{t\in I}f(\gamma(t))\big]$.
\label{ch3:t:compo}\end{Th}

\begin{proof} Since $f\in\mathscr{I}(\gamma;x)$, it must be bounded on trace$(\gamma)$ and hence we can consider the interval $J$. Clearly, $\varphi$ is continuous on $J$ and $J$ is compact $\Longrightarrow$ $\varphi$ is uniformly continuous on $J$. Let $\epsilon>0$ be arbitrary. Then $\exists\,\delta>0$ such that $|\varphi(u)-\varphi(v)|<\epsilon$  whenever $u,v\in J$ with $| u-v|<\delta$ $\cdots\cdots$ (1). 
\\Also, $\varphi\circ f$ is a bounded function on trace$(\gamma)$ to $\R$. So, $\exists$ $M>0$ such that $|(\varphi\circ f)(x)|<M$, $\forall\,x\in \text{trace}(\gamma)$ $\cdots\cdots$ (2). 
\\Let $\delta':=\min\{\delta, \frac{\epsilon}{2M}\}>0$. Hence $\exists$ $\eta>0$ such that 
$\sum\limits_{i=1}^{n}\omega(f, \gamma, \Delta_i)C(\gamma,x,\Delta_i)<\delta'^2$, $\forall \,P=\{\Delta_i\}_{i=1}^n\in\mathcal{P}_\eta(I)$ $\cdots\cdots$ (3) [ in view of Theorem \ref{ch3:t:ns3} as $f\in\mathscr{I}(\gamma;x)$ ]. 
\\Again, for a fixed $P=\{\Delta_i\}_{i=1}^n\in \mathcal{P}_\eta(I)$, let $\sigma:=\big\{ i\in\{1,2,...,n\}: \omega(f, \gamma, \Delta_i)<\delta'\big\}$. Then,
\\$\sum\limits_{i\notin\sigma}\omega(f, \gamma, \Delta_i)C(\gamma,x,\Delta_i)$ $\leq$ $\sum\limits_{i=1}^{n}\omega(f, \gamma, \Delta_i)C(\gamma,x,\Delta_i)$ $<\delta'^2$ [ by (3) ] \\$\Longrightarrow$ $\delta'$ $\sum\limits_{i\notin\sigma}C(\gamma,x,\Delta_i)$ $\leq \sum\limits_{i\notin\sigma}\omega(f, \gamma, \Delta_i)C(\gamma,x,\Delta_i)$ $<\delta'^2$ [ $\because i\notin\sigma$ 
$\Longrightarrow$ $\omega(f, \gamma, \Delta_i)\geq\delta'$ ] \\$\Longrightarrow$ $\sum\limits_{i\notin\sigma}C(\gamma,x,\Delta_i)$ $<\delta'$ $\cdots\cdots$ (4). 
\\Again, $\omega(\varphi\circ f, \gamma, \Delta_i)$ = $\displaystyle\sup_{t_i,s_i\in\Delta_i}$ $| (\varphi\circ f)(\gamma(t_i))-(\varphi\circ f)(\gamma(s_i))|$ $\leq$ $\displaystyle\sup_{t_i\in\Delta_i}| (\varphi\circ f)(\gamma(t_i))|+\displaystyle\sup_{s_i\in\Delta_i}| (\varphi\circ f)(\gamma(s_i))|\leq2M$, $\forall i=1,2,...,n$ $\cdots\cdots$ (5) [ by (2) ]. \\Also, for any $i\in\sigma$, $\omega(f, \gamma, \Delta_i)<\delta'$ 
i.e. $\displaystyle\sup_{t_i,s_i\in\Delta_i}$ $| f(\gamma(t_i))- f(\gamma(s_i))| <\delta'$ 
\\$\Longrightarrow$ $| f(\gamma(t_i))- f(\gamma(s_i))| <\delta'\leq\delta$, $\forall\,t_i,s_i\in\Delta_i$ 
\\ $\Longrightarrow$ $| (\varphi\circ f)(\gamma(t_i))-(\varphi\circ f)(\gamma(s_i))|<\epsilon$, $\forall\,t_i,s_i\in\Delta_i$  [ by (1) ] \\$\Longrightarrow$  $\displaystyle\sup_{t_i,s_i\in\Delta_i}$ $| (\varphi\circ f)(\gamma(t_i))-(\varphi\circ f)(\gamma(s_i))|$ $\leq\epsilon$ i.e. $\omega(\varphi\circ f, \gamma, \Delta_i)$ $\leq\epsilon$, $\forall i\in\sigma$ $\cdots\cdots$ (6). 
\\Now,
$\sum\limits_{i=1}^{n}\omega(\varphi\circ f, \gamma, \Delta_i)C(\gamma,x,\Delta_i)$
\\ = $\sum\limits_{i\in\sigma}\omega(\varphi\circ f, \gamma, \Delta_i)C(\gamma,x,\Delta_i)$ 
+ $\sum\limits_{i\notin\sigma}\omega(\varphi\circ f, \gamma, \Delta_i)C(\gamma,x,\Delta_i)$
\\$\leq$ $\epsilon$ $\sum\limits_{i\in\sigma}C(\gamma,x,\Delta_i)$ + $\sum\limits_{i\notin\sigma}\omega(\varphi\circ f, \gamma, \Delta_i)C(\gamma,x,\Delta_i)$ [ by (6) ]
\\$\leq$ $\epsilon$ $\sum\limits_{i\in\sigma}C(\gamma,x,\Delta_i)$ + 2 $M$ $\sum\limits_{i\notin\sigma}C(\gamma,x,\Delta_i)$ [ by (5) ]
\\< $\epsilon$ $\sum\limits_{i\in\sigma}C(\gamma,x,\Delta_i)$ + 2 $M$ $\delta'$ [ by (4) ]
\\ $\leq$ $\epsilon$ $C(\gamma,x)$ + $\epsilon$ \\= $\epsilon$ $\{C(\gamma,x)+1\}$ [ where $C(\gamma,x)<\infty$  as $ \gamma $ is comparable with respect to $ x$ ]
\\Since $P=\{\Delta_i\}_{i=1}^n\in\mathcal{P}_\eta(I)$ is arbitrary, $\varphi\circ f\in\mathscr{I}(\gamma;x)$ [ in view of Theorem \ref{ch3:t:ns3} ].
\end{proof}

\begin{Cor} Let $X$ be a bounded primitive topological evs over the field $\K$ and  $\gamma:I\to  X$ be a curve comparable with respect to some $x(\neq\theta)\in X$. Then, $f\in\mathscr{I}(\gamma;x)$ $\Longrightarrow$ $| f|$ $\in\mathscr{I}(\gamma;x)$.
\label{ch3:c:mod}\end{Cor}

\begin{Def} Let $\gamma:[a,b]\to  X$ [ $X$ being a bounded primitive topological evs over the field $\K$ ] be any  curve such that any two points of trace$(\gamma)$ are comparable with respect to the partial order `$\leq$' of the evs $X$. The curve $\gamma$ is said to be \emph{monotone increasing}\index{Monotone curve} if $\gamma(t)\leq \gamma(t')$, $\forall t, t'\in [a,b]$ with $t< t'$ and \emph{monotone decreasing} if $\gamma(t')\leq \gamma(t)$, $\forall t, t'\in [a,b]$ with $t< t'$.
\end{Def}

\begin{Res}
	Any monotone increasing or decreasing curve $\gamma:[a,b]\to  X$ $[$ $X$ being a bounded primitive topological evs over the field $\K$ $]$ is comparable with respect to any $x\in X\smallsetminus\{\theta\}$.
\label{resmomotone}	\end{Res}

\begin{proof}
	Let $X$ be a bounded primitive topological evs over the field $\K$ and $\gamma:[a,b]\to  X$ be a monotone increasing curve. Therefore, $\gamma(t)\leq \gamma(t')$, $\forall t, t'\in [a,b]$ with $t< t'$. So, for any $x\in X\smallsetminus\{\theta\}$, $C_x(\gamma(t))\leq C_x(\gamma(t'))$, $\forall t, t'\in [a,b]$ with $t< t'$ [ $\because C_x$ is a monotone increasing function $\forall x\in X\smallsetminus\{\theta\}$, by Result \ref{ch3:r:basiccomp} (i)]. \\Now, for any partition $P=\{ a=t_0<t_1<\cdots<t_n=b \}$ of $[a,b]$,
	\\$C(\gamma,x, P)$
	\\$=\sum\limits_{i=1}^{n} \big|C_x(\gamma(t_i))-C_x(\gamma(t_{i-1})) \big|$
	\\$=\sum\limits_{i=1}^{n} \big\{C_x(\gamma(t_i))-C_x(\gamma(t_{i-1})) \big\}$	
	\\$=C_x(\gamma(b))-C_x(\gamma(a))$.
	\\Hence $C(\gamma, x)=\underset{\|P\|\to0}{\lim}C(\gamma,x, P)=C_x(\gamma(b))-C_x(\gamma(a))<\infty$. 
	\\Similarly, it can be shown that if $\gamma:[a,b]\to  X$ is monotone decreasing then, $C(\gamma, x)=C_x(\gamma(a))-C_x(\gamma(b))$ for any $x\in X\smallsetminus\{\theta\}$.
	\\Therefore, any monotone increasing or decreasing curve in a bounded primitive evs $X$ is comparable with respect to any $x\in X\smallsetminus\{\theta\}$.
	
	\end{proof}

\begin{Th} Let $\gamma:I\to  X$ $[$ $X$ being a bounded primitive topological evs over the field $\K$ $]$ be a monotone increasing curve and $x\in X\smallsetminus\{\theta\}$. If $f \in \mathscr{I} (\gamma;x)$ with $f(\gamma(t)) \geq 0$, $\forall t\in I$ then $\displaystyle\int\limits_{\gamma} f dx \geq 0$. Also, if $f$ is a constant function with value $k$, then $\displaystyle\int\limits_{\gamma} f dx$ = $k C(\gamma,x)$ $[C(\gamma,x)$ being the comparing index of $\gamma$ with respect to $x]$.
\label{ch3:t:pos_cons}\end{Th}
 
\begin{proof}
Let $\gamma:I\to  X$ be a monotone increasing curve and $x\in X\smallsetminus\{\theta\}$. Then $\gamma$ is comparable with respect to $x$ [by Result \ref{resmomotone}]. Let $f \in \mathscr{I}(\gamma;x)$ such that $f(\gamma(t)) \geq 0$, $\forall t\in I$. Then for any partition $P=\{ x_0<x_1<\cdots<x_n \}$ of $I$, \\$\gamma(x_{i-1})\leq\gamma(x_i)$, $\forall i=1,2,...,n$ [ $\because$ $\gamma$ is monotone increasing ] \\$\Longrightarrow$ $C_x(\gamma(x_i))\geq C_x(\gamma(x_{i-1}))$, $\forall i=1,2,...,n$ [  in view of Result \ref{ch3:r:basiccomp} (i)] \\$\Longrightarrow$ $\Delta\gamma_i\geq0$, $\forall i=1,2,...,n$ \\$\Longrightarrow$ $S(P,f,\gamma)$ = $\sum\limits_{i=1}^{n}f(\gamma(s_i))$ $\Delta\gamma_i\geq0$ [ where, $s_i\in[x_{i-1},x_i]$ are arbitrary transitory points $\forall i=1,2,...,n$ ]. \\Thus, $S(P,f,\gamma)\geq0$ for any partition $P$ of $I$ $\Longrightarrow$ $\underset{\|P\|\to0}{\lim}S(P,f,\gamma)\geq0$ i.e. $\displaystyle\int\limits_{\gamma} f dx\geq0$.

Now, let $f$ be a constant function on $\gamma$ with $f(\gamma(t))=k$, $\forall t\in I$. Then,
\begin{align*}
& S(P,f,\gamma) = \sum\limits_{i=1}^{n}f(\gamma(s_i))\big\{C_x(\gamma(x_i))-C_x(\gamma(x_{i-1})) \big\} \text{[ where, } s_i\in[x_{i-1},x_i], \forall i=1,2,...,n]\\
&\hspace{1.8cm} =\sum\limits_{i=1}^{n}k\ \big|C_x(\gamma(x_i))-C_x(\gamma(x_{i-1})) \big| \\
&\hspace{1.8cm} =k \sum\limits_{i=1}^{n} \big|C_x(\gamma(x_i))-C_x(\gamma(x_{i-1})) \big|
\end{align*}
$\therefore$ $\underset{\|P\|\to0}{\lim}S(P,f,\gamma)$ = $\underset{\|P\|\to0}{\lim}k \sum\limits_{i=1}^{n} \big|C_x(\gamma(x_i))-C_x(\gamma(x_{i-1})) \big|$ = $k\underset{\|P\|\to0}{\lim} \sum\limits_{i=1}^{n} \big|C_x(\gamma(x_i))-C_x(\gamma(x_{i-1})) \big|$ 
\\= $k C(\gamma,x)$ i.e. $\displaystyle\int\limits_{\gamma} f dx$ = $k C(\gamma,x)$.
\end{proof} 
 
 \begin{Cor}
 	For a monotone increasing curve $\gamma:I\to  X$ {\em[}$X$ being a bounded primitive topological evs over the field $\K${\em]} and $x\in X\smallsetminus\{\theta\}$, $C(\gamma,x)=\displaystyle\int\limits_{\gamma}dx$.
 \end{Cor}

\section{Space of Integrable Functions}\markright{Space of Integrable Functions}

In this section we have shown that the collection of all non-negative valued  functions integrable on a comparable curve in a bounded primitive evs again forms an evs under suitable operations and partial order. Further, we can provide it a topology to form a topological evs. Finally we have defined an order-functional on this evs applying the line integral.

\begin{Th}Let $X$ be a bounded primitive topological evs over the field $\K$ and $\gamma:I\to  X$ be a curve comparable  with respect to some $x(\neq\theta)\in X$. Then the set\\ \centerline{$\mathcal{F}_\gamma:=\Big\{ f:X\to[0, \infty)\,\big|\,f\in\mathscr{I}(\gamma;x)\Big\}$} forms a balanced and convex evs over the field $\K$.
\end{Th}

\begin{proof} Clearly, $\mathcal{F}_\gamma\neq\emptyset$ as any constant function on $X$ having value in $[0, \infty)$, belongs to $\mathcal{F}_\gamma$. Let addition, scalar multiplication and partial order on $\mathcal{F}_\gamma$ be defined by:

(i) $(f+g)(x)$ := $f(x)+g(x)$, $\forall\, x\in X$, $\forall\, f, g\in \mathcal{F}_\gamma$.

(ii) $(\alpha\cdot f)(x)$ := $|\alpha| f(x)$, $\forall\, x\in X$, $\forall\,\alpha\in \K$, $\forall\, f\in \mathcal{F}_\gamma$.

(iii) $f\leq g$ in $\mathcal{F}_\gamma$ $\Longleftrightarrow$ $f(x)\leq g(x)$, $\forall\, x\in X$.
\\Clearly, $f+g,\alpha\cdot f\in\mathcal{F}_\gamma$, $\forall\, f, g\in \mathcal{F}_\gamma$, $\forall\,\alpha\in \K$ [in view of Proposition \ref{p:prop} (i)].
\\$\mathbf{A_{1}}:$ Clearly, $(\mathcal{F}_\gamma, +)$ is a commutative semigroup with identity $f_\theta$ where, $f_\theta:X\to [0,\infty)$ is defined by : $f_\theta(y)=0$, $\forall y\in X$.
\\$\mathbf{A_{2}}:$ Let $f, g, h\in \mathcal{F}_\gamma$ with $f\leq g$. Then $f(x)\leq g(x)$, $\forall x\in X$ $\Longrightarrow$ $f(x)+h(x)\leq g(x)+h(x)$, $\forall x\in X$ $\Longrightarrow$ $(f+h)(x)\leq (g+h)(x)$, $\forall x\in X$ $\Longrightarrow$ $f+h\leq g+h$. \\Again, $|\alpha| f(x)$ $\leq$ $|\alpha| g(x)$, $\forall x\in X, \forall\alpha\in\K$ $\Longrightarrow$ $(\alpha\cdot f)(x)\leq (\alpha\cdot g)(x)$, $\forall x\in X, \forall\alpha\in\K$ $\Longrightarrow$ $\alpha\cdot f\leq \alpha\cdot g, \forall \alpha\in\K$.
\\$\mathbf{A_{3}}:$ For any $\alpha, \beta\in\K$ and $f, g\in\mathcal{F}_\gamma$, 

\textbf{(i)} $\big(\alpha\cdot(f+g)\big)(x)$ = $|\alpha|(f+g)(x)$ = $|\alpha|\big(f(x)+g(x)\big)$ = $|\alpha| f(x)+|\alpha| g(x)$ = $(\alpha\cdot f)(x)+(\alpha\cdot g)(x)$ = $\big(\alpha\cdot f+\alpha\cdot g\big)(x)$, $\forall\,x\in X$. Therefore $\alpha\cdot(f+g)=\alpha\cdot f+\alpha\cdot g$. 

\textbf{(ii)} $\big(\alpha(\beta\cdot f)\big)(x)$ = $|\alpha|(\beta\cdot f)(x)$ = $|\alpha||\beta| f(x)$ = $\big((\alpha\beta)\cdot f\big)(x)$, $\forall\,x\in X$. Therefore $\alpha(\beta\cdot f)=(\alpha\beta)\cdot f$.

\textbf{(iii)} $\big((\alpha+\beta)\cdot f\big)(x)$ = $|\alpha+\beta| f(x)$ $\leq \big(|\alpha|+|\beta|\big)f(x)$ [ $\because f(x)\geq0, \forall\, x\in X$ ] = $|\alpha| f(x)+|\beta| f(x)$ = $\big(\alpha\cdot f+\beta\cdot f\big)(x), \forall\, x\in X$. Therefore $(\alpha+\beta)\cdot f\leq\alpha\cdot f+\beta\cdot f$. 

\textbf{(iv)} Clearly, $1\cdot f=f, \forall\, f\in \mathcal{F}_\gamma$.
\\$\mathbf{A_{4}}:$ For $\alpha\in\K$ and $f\in \mathcal{F}_\gamma$, $\alpha\cdot f=f_\theta$ $\Longleftrightarrow$ $(\alpha\cdot f)(x)=f_\theta(x)$, $\forall\, x\in X$ $\Longleftrightarrow$ $|\alpha| f(x)=0$, $\forall\, x\in X$ $\Longleftrightarrow$  $\alpha=0$ or $f(x)=0$, $\forall\, x\in X$ $\Longleftrightarrow$ $\alpha=0$ or $f=f_\theta$.
\\$\mathbf{A_{5}}:$ For any $f\in\mathcal{F}_\gamma$, $\big\{f+(-1)\cdot f\big\}=f_\theta$ $\Longleftrightarrow$ $\big(f+(-1)\cdot f\big)(x)=0, \forall\, x\in X$ $\Longleftrightarrow$ $2f(x)=0, \forall\, x\in X$ $\Longleftrightarrow$ $f=f_\theta$. Since $ f(x)\geq0,\forall\,x\in X,\forall\,f\in\mathcal{F}_\gamma $, it follows that $ \big[\mathcal{F}_\gamma\big]_0=\{f_\theta\}$. Thus $\big\{f+(-1)\cdot f\big\}=f_\theta$ $\Longleftrightarrow$ $ f\in\big[\mathcal{F}_\gamma\big]_0=\{f_\theta\}$.
\\$\mathbf{A_{6}}:$ Clearly, $f_\theta\leq f, \forall \, f\in \mathcal{F}_\gamma$.
\\Also, for any $\alpha\in\K$ with $|\alpha|\leq1$ and $f\in\mathcal{F}_\gamma$, $(\alpha\cdot f)(x)$ = $|\alpha| f(x)$ $\leq f(x)$, $\forall\, x\in X$ [$\because  f(x)\geq0,\ \forall\,x\in X$] $\Longrightarrow$ $\alpha\cdot f\leq f$, $\forall f\in \mathcal{F}_\gamma$, $\forall\alpha\in\K$ with $|\alpha|\leq1$. Hence $\mathcal{F}_\gamma$ is a balanced evs over $\K$ [ in view of Definitions \ref{d:evs} and \ref{ch1:d:balanced} ]. 
\\Again, for any $\alpha,\beta\geq0$  and $f\in\mathcal{F}_\gamma$, $\big((\alpha+\beta)\cdot f\big)(y)$ = $|\alpha+\beta|f(y)$ = $(|\alpha|+|\beta|) f(y)$ = $|\alpha|f(y)+|\beta|f(y)$ = $(\alpha\cdot f+\beta\cdot f)(y)$, $\forall y\in X$ $\Longrightarrow$ $(\alpha+\beta)\cdot f=\alpha\cdot f+\beta\cdot f$. Hence $\mathcal{F}_\gamma$ is a convex evs over $\K$ [in view of Definition \ref{ch1:d:convex}]. 
\end{proof}

\begin{Th} Let $X$ be a bounded primitive topological evs over the field $\K$ and $\gamma:I\to  X$ be a curve comparable  with respect to some $x(\neq\theta)\in X$. Then $\mathcal{F}_\gamma$ forms a topological evs over the field $\K$ with respect to the point open topology. Moreover, the space is Tychonoff. 
\end{Th}

\begin{proof} Let $\tau$ denote the usual topology on the evs $[0,\infty)$ with respect to which it forms a topological evs over the field $\K$. Let 
\\\centerline{$W(x, U):=\big\{ f\in\mathcal{F}_\gamma : f(x)\in U\big\}$ for any $x\in X$ and $U\in\tau$.} Then $\big\{W(x, U) : x\in X\,\,\&\,\,U\in \tau\big\}$ forms a subbase for the point open topology say, $\tau_\gamma$ on $\mathcal{F}_\gamma$. An arbitrary basic open set in this topology is of the form\\
\centerline {$ \bigcap\limits_{i=1}^{n}$ $W\big(x_i, U_i\big)=\big\{ f\in\mathcal{F}_\gamma : f(x_i)\in U_i,\forall\,i=1,\ldots,n\big\} $} where $ x_i\in X $ and $ U_i\in\tau$, $\forall i=1,2,...,n$.

Consider $\mathcal{F}_\gamma$ with the point open topology. It is a well-known fact that convergence in point open topology is equivalent to the point-wise convergence.

Let $\{f_n\}_{n\in D}$ and $\{g_n\}_{n\in D}$ be two nets in $\mathcal{F}_\gamma$ such that $f_n\to f$ and $g_n\to g$ in $\mathcal{F}_\gamma$. Therefore $f_n(x)\to f(x)$ and $g_n(x)\to g(x)$, $\forall\, x\in X$ $\Longrightarrow$ $f_n(x)+g_n(x)\to f(x)+g(x)$, $\forall\, x\in X$ [since addition is continuous in the evs $[0, \infty)$] i.e. $(f_n+g_n)(x)\to(f+g)(x)$, $\forall\, x\in X$ $\Longrightarrow$ $(f_n+g_n)\to(f+g)$ in $\big(\mathcal{F}_\gamma, \tau_\gamma\big)$.
Hence the addition is continuous in $\mathcal{F}_\gamma$.

Let $\{f_n\}_{n\in D}$ be a net in $\mathcal{F}_\gamma$ and $\{\alpha_n\}_{n\in D}$ be a net in $\K$ such that $f_n\to f$ in $\mathcal{F}_\gamma$ and $\alpha_n\to \alpha$ in $\K$. Therefore $f_n(x)\to f(x)$ $\forall\, x\in X$. Now for any $x\in X$,
\begin{align*}
&\big|(\alpha_n\cdot f_n)(x)-(\alpha\cdot f)(x)\big|= \big||\alpha_n| f_n(x)-|\alpha| f(x) \big|\\
&\hspace{4cm}=\big||\alpha_n| f_n(x)-|\alpha_n| f(x)+|\alpha_n| f(x)-|\alpha| f(x)\big|\\
&\hspace{4cm} \leq|\alpha_n| \big| f_n(x)-f(x)\big| + | f(x)|\big||\alpha_n|-|\alpha|\big|\\
&\hspace{4cm}\to0\, \big[\text{ since }  |\alpha_n|\to|\alpha| \text{ and } f_n(x)\to f(x)\big].
\end{align*}
$\therefore \alpha_n\cdot f_n\to\alpha\cdot f$ in $\mathcal{F}_\gamma$. Hence the scalar multiplication is continuous in $\mathcal{F}_\gamma$.

Let $\{(f_n, g_n)\}_{n\in D}$ be a net in $\mathcal{F}_\gamma\times\mathcal{F}_\gamma$ [ provided with the product topology ] converging to some $(f,g)\in\mathcal{F}_\gamma\times\mathcal{F}_\gamma$ such that $f_n\leq g_n$, $\forall\, n\in D$. So, $f_n\to f$,  $g_n\to g$ in $\mathcal{F}_\gamma$ . Therefore, $f_n(x)\to f(x)$, $g_n(x)\to g(x)$, $\forall\, x\in X$ and $f_n(x)\leq g_n(x)$, $\forall\, x\in X$, $\forall\, n\in D$ $\Longrightarrow$ $f(x)\leq g(x)$, $\forall\, x\in X$ [ $\because$ `$\leq$' is closed in evs $[0, \infty)$ ] $\Longrightarrow$ $f\leq g$ in $\mathcal{F}_\gamma$.
Hence the partial order is closed in $\mathcal{F}_\gamma$.

Thus, $\big(\mathcal{F}_\gamma, \tau_\gamma\big)$ forms a topological evs over the field $\K$. Since $\mathcal{F}_\gamma\subseteq$ $[0,\infty)^X$ where $[0,\infty)$ is a Tychonoff space and $\tau_\gamma$ is the point open topology, so $\big(\mathcal{F}_\gamma, \tau_\gamma\big)$ is also a Tychonoff space. 
\end{proof}

\begin{Th} Let $X$ be a bounded primitive topological evs over the field $\K$ and $\gamma:I\to X$ be a monotone increasing curve comparable  with respect to some $x(\neq\theta)\in X$. Then, the map $T:\mathcal{F}_\gamma\to [0,\infty)$ defined by: $T(f):=\displaystyle\int\limits_{\gamma}fdx$ is an order-functional on $\mathcal{F}_\gamma$. Moreover, $T$ is a surjection $\Longleftrightarrow$ the comparing index of $\gamma$ with respect to $x$ is non-zero.
\end{Th}

\begin{proof} Let us define a map  $T$ on $\mathcal{F}_\gamma$ by: $T(f):=\displaystyle\int\limits_{\gamma}fdx$, $\forall f\in \mathcal{F}_\gamma$.
Since $\gamma$ is monotone increasing, for any $f\in\mathcal{F}_\gamma$, $\displaystyle\int\limits_{\gamma}fdx\geq0$ [by Theorem \ref{ch3:t:pos_cons}].
\vspace{0.1cm}
\\ Therefore $T$ is a map from $\mathcal{F}_\gamma$ to $[0,\infty)$. Also, for any $f, g\in \mathcal{F}_\gamma$ and $\alpha\in \K$ we have,
\\(i) $T(f+g)$ = $\displaystyle\int\limits_{\gamma}(f+g)dx$ = $\displaystyle\int\limits_{\gamma}fdx$ + $\displaystyle\int\limits_{\gamma}gdx$ [by Proposition \ref{p:prop}(i)] = $T(f)$ + $T(g)$.
\vspace{0.1cm}
\\(ii) $T(\alpha\cdot f)$ = $T(|\alpha| f)$ [by definition of scalar multiplication in $\mathcal{F}_\gamma$] = $\displaystyle\int\limits_{\gamma}(|\alpha| f)dx$ = $|\alpha|\displaystyle\int\limits_{\gamma}fdx$ [by Proposition \ref{p:prop}(i)] = $|\alpha| T(f)$.
\vspace{0.1cm}
\\(iii) Let $f\leq g$ in $\mathcal{F}_\gamma$. Then for any partition $P=\{t_0<t_1<\cdots<t_n\}$ of $I$, \\$S(P,f,\gamma)$ = $\sum\limits_{i=1}^{n}f\big(\gamma(s_i)\big)\Big\{ C_x\big(\gamma(t_i)\big)-C_x\big(\gamma(t_{i-1})\big)\Big\}$  [ where $s_i\in[t_{i-1},t_i], \forall\,i=1,2,\dots,n$ ] $\leq\sum\limits_{i=1}^{n}g\big(\gamma(s_i)\big)\Big\{ C_x\big(\gamma(t_i)\big)-C_x\big(\gamma(t_{i-1})\big)\Big\}$ = $S(P,g,\gamma)$ $\Longrightarrow$ $\underset{||P||\to0}{\lim}
S(P,f,\gamma)\leq \underset{||P||\to0}{\lim}
S(P,g,\gamma)$ $\Longrightarrow$ $\displaystyle\int\limits_{\gamma}fdx$ $\leq\displaystyle\int\limits_{\gamma}gdx$ i.e. $T(f)\leq T(g)$.
\vspace{0.2cm}
\\Since $\mathcal{F}_\gamma$ is a balanced evs over the field $\K$, $T$ is an order-functional on $\mathcal{F}_\gamma$ [in view of Theorem \ref{ch1:t:of_in_b_evs}].

Now, let $C(\gamma, x)$ [the comparing index of $\gamma$ with respect to $x$] be non-zero and $r\in [0,\infty)$ be arbitrary. Define a function $g$ on $X$ as: $g(y)=\frac{r}{C(\gamma, x)}$, $\forall\, y\in X$. Since $g$ is a constant function with a non-negative value, so $g\in\mathcal{F}_\gamma$.\\ Also by Theorem \ref{ch3:t:pos_cons}, $\displaystyle\int\limits_{\gamma}gdx=\tfrac{r}{C(\gamma, x)}$ $C(\gamma, x)$ = $r$. 
Therefore, $T(g)=r$ which implies that $T$ is a surjection. \\Again, for any $f\in \mathcal{F}_\gamma$, $| T(f)|$ = $\left|\;\displaystyle\int\limits_{\gamma}fdx\right|$ $\leq$ $M\, C(\gamma, x)$ where, $M>0$ [by Proposition \ref{p:prop} (iii)]. So, $C(\gamma, x)=0$ $\Longrightarrow$ $T(f)=0$, $\forall\, f\in \mathcal{F}_\gamma$ $\Longrightarrow$ $T$ is not a surjection.

Hence $T$ is a surjection $\Longleftrightarrow$ $C(\gamma, x)\neq0$.
\end{proof}

\section*{Conclusion}
We conclude this article with some future problems in this field.\\
(1) Does the order-functionals constructed in this article form the exhaustive list of order-functionals on a bounded primitive topological evs over the field $\K$ ?\\
(2) Is it possible to construct a measure using the order-functional on a bounded primitive topological evs over the field $\K$ ?\\

\noindent{\bf Disclosure statement :} The authors report that there are no competing interests to declare.

\end{document}